\documentclass[11pt,a4paper]{article}
\usepackage[T1]{fontenc}
\usepackage{lmodern}
\usepackage[english]{babel}
\usepackage{amsmath,amssymb,amsthm,mathtools,array,longtable,xcolor}
\usepackage[textwidth=152mm,textheight=230mm,centering]{geometry}
\usepackage[colorlinks=true,linkcolor=blue,citecolor=blue,urlcolor=blue,bookmarksopen=true,bookmarksopenlevel=1,bookmarksnumbered=true,linktoc=all]{hyperref}
\hypersetup{pdftitle={Classification of locally sharply doubly transitive transformation groups in dimension three},pdfauthor={Andrei A. Simonov}}
\def\seriesprint#1#2\relax{#1_{#2}}
\DeclareRobustCommand{\seriesid}[1]{\texorpdfstring{\ensuremath{\seriesprint#1\relax}}{#1}}
\newcommand{\modelrow}[1]{\leavevmode\phantomsection\label{model:#1}\seriesid{#1}}
\newcommand{\modelparams}[2]{\par\smallskip{\footnotesize\textit{Class parameters:} #1.\par\textit{Group parameters:} #2.}}
\newtheorem{theorem}{Theorem}
\newtheorem{lemma}{Lemma}
\newtheorem{proposition}{Proposition}
\theoremstyle{definition}

\newtheorem{remark}{Remark}
\newtheorem*{defn}{Definition}
\newcommand{\R}{\mathbb R}

\newcommand{\h}{\mathfrak h}
\newcommand{\tL}{\mathfrak t}
\newcommand{\Aut}{\operatorname{Aut}}
\ifdefined\audittracked
\newcommand{\tooluse}[1]{{\color{red}#1}}
\else
\newcommand{\tooluse}[1]{#1}
\fi
\title{Classification of locally sharply doubly transitive transformation groups in dimension three}
\author{Andrei A. Simonov\\[3pt]\small Novosibirsk State University, Novosibirsk, Russia\\\small\texttt{a.simonov@g.nsu.ru}}
\date{}

\begin{document}
\maketitle
\begin{abstract}
We classify effective, locally transitive real analytic actions of local Lie groups on connected three-dimensional manifolds for which the orbit map of some ordered pair of points is a local diffeomorphism at the identity. Equivalently, two conjugate isotropy subalgebras are complementary in the Lie algebra of the group. Up to local equivalence, every such action belongs to exactly one of seven nonsolvable and nineteen solvable families. We give explicit transformations and determine all regular pairs in each family. Exactly fifteen families admit a subgroup of translations in suitable local coordinates.
\end{abstract}
\noindent\textbf{Keywords:} local Lie group, sharp double transitivity, Lie algebra, isotropy subalgebra, nilradical, homogeneous space.
\clearpage
\phantomsection\label{nav:toc}
\pdfbookmark[1]{Contents}{toc-main}
{\small\tableofcontents}
\clearpage
\section{Introduction}\label{sec:intro}

The problem of constructing locally multiply transitive transformation groups arises, in particular, in the geometry of physical structures. Mikhailichenko studied the relation between local transformation groups and nondegenerate multicomponent functions in \cite{mikh,mikhbook}. In \cite[pp.~223--224]{mikh89} he distinguishes isomorphism of parameter groups, isomorphic similarity, and similarity of transformation groups. Isomorphic groups can act inequivalently on spaces of the same dimension. A classification of Lie algebras alone therefore does not classify local transformation groups. Gorbatsevich and Onishchik \cite[Ch.~6, \S1.1, Theorem~1.1]{goroni} express this distinction in terms of local similarity and local isomorphism. Here equivalence means local similarity, allowing both a change of coordinates on the space and an isomorphism of the parameter groups.

Mikhailichenko \cite{mikh97} and Kyrov \cite{kyrov08} classified locally simply transitive transformation groups of $\R^3$ and $\R^4$, respectively. The construction of locally doubly transitive transformation groups of the plane was studied in \cite{kyrovmikh18,kyrovplane}. In dimension three Kyrov investigated local extensions of the translation group \cite{kyrov21,kyrov,kyrov-aff22,kyrov24} and gave finite transformations for three previously obtained Lie algebras of vector fields \cite{kyrov23}. Related problems in dimension four are treated in \cite{kyrov4,avan25}. We impose no assumption on the existence of a translation subgroup.

Kramer \cite{kramer} gave a new proof of Tits's classification of doubly transitive Lie groups. The results of Kalscheuer and Tits (see \cite[Theorems~5.14 and~7.4]{kramer}) imply that a globally sharply doubly transitive Lie group action on a connected manifold of positive dimension is possible only in dimensions $1,2,4$. Our question is local. The orbit map of an ordered pair must be a local diffeomorphism, but we do not require transitivity on all ordered pairs of distinct points. Doubrov \cite{doubrov} classified transitive actions of nonsolvable Lie algebras on real and complex three-dimensional spaces. In the nonsolvable case our problem is to identify the actions in that classification with two complementary conjugate isotropy subalgebras. We derive the list independently and give the finite transformations.

Let $\h$ be the isotropy subalgebra at a point. If the isotropy subalgebra at another point is complementary to $\h$, then $\dim\tL=6$ and $\dim\h=3$, where $\tL$ is the Lie algebra of the action. We first determine all such pairs $(\tL,\h)$. In the nonsolvable case we use the Levi--Malcev decomposition \cite{levi,malcev} and study the action of a Levi subalgebra on the radical. In the solvable case we determine the nilradical $\mathfrak n$, the possible intersections $\h\cap\mathfrak n$, and the derivations preserving them. For each pair we then give the transformations and determine when the images of two points uniquely specify a transformation near the identity.

The classification comprises seven nonsolvable and nineteen solvable families. A single Lie algebra gives rise to three inequivalent actions in $R_3$--$R_5$. The algebra $\mathfrak{gl}_2(\R)\ltimes\R^2$ even gives infinitely many classes in $N_3$. Exactly fifteen of the twenty-six families admit a translation subgroup. The hypothesis imposed in \cite{kyrov,kyrov-aff22,kyrov24} thus excludes eleven families.

Section~\ref{sec:localmain} establishes a criterion for local sharp double transitivity. Section~\ref{summary17} states the main theorem and gives the transformations. Sections~\ref{nonres13} and~\ref{solv13} determine the possible isotropy subalgebras. Section~\ref{complete21} completes the proof of exhaustiveness. We apply the translation criterion of Section~\ref{translations03} in Section~\ref{omissions}.

\section{The local problem and a criterion for sharp double transitivity}\label{sec:localmain}
Let $M$ be a connected real analytic three-manifold and $T$ a local Lie group acting effectively and analytically on $M$. Write $\tL$ for its Lie algebra of vector fields. We work on a common domain on which the action is locally transitive.
\begin{defn}
An ordered pair $(p,q)$ is \emph{regular} if the orbit map $g\mapsto(g(p),g(q))$ is a local diffeomorphism at the identity. The action is \emph{locally sharply doubly transitive} if it admits a regular pair.
\end{defn}
This condition concerns a neighborhood of the identity. It does not require sharp transitivity on all ordered pairs of distinct points or even a transformation interchanging the two points. Equivalence is defined by \eqref{action-equivalence02}. We consider germs of analytic vector fields and leave aside equivalence of global extensions. Our bracket convention is $[X,Y]f=X(Yf)-Y(Xf)$. For derivations in extensions we specify whether the operator is $[D,u]$ or $[u,D]$.

The symbol $\dotplus$ denotes a vector space direct sum. For a left action the map $A\mapsto A^+$, where $A^+(p)=\left.\frac{d}{dt}\right|_0\exp(tA)p$, reverses the sign of the bracket. We use the isomorphism $A\mapsto -A^+$ from the Lie algebra of the group to the algebra of vector fields. The sign does not affect the kernels of evaluation maps.

\begin{theorem}\label{criterion01}
Let $T$ act effectively and locally transitively on a three-manifold $M$, and let $p,q\in M$. Then the following conditions are equivalent.
\begin{enumerate}
\item The pair $(p,q)$ is regular.
\item The evaluation map
\begin{equation}\label{loc-eval}
\mathcal E_{p,q}:\tL\longrightarrow T_p M\oplus T_q M,\qquad X\longmapsto (X(p),X(q))
\end{equation}
is a vector space isomorphism.
\item $\tL=\h_p\dotplus\h_q$, where $\h_p,\h_q$ are the respective isotropy subalgebras.
\end{enumerate}
In this case $\dim\tL=6$ and $\dim\h_p=\dim\h_q=3$.
\end{theorem}
\begin{proof}
Under the identification $A\mapsto A^+$, the differential of the orbit map at the identity is \eqref{loc-eval}. The inverse function theorem gives the equivalence of the first two conditions. Local transitivity implies that each isotropy subalgebra has codimension three. The kernel of \eqref{loc-eval} is $\h_p\cap\h_q$. If $\tL=\h_p\dotplus\h_q$, then $\dim\h_p=\dim\h_q=\dim\tL-3$ implies $\dim\tL=6$, so the injective map \eqref{loc-eval} is an isomorphism. Conversely, an isomorphism gives $\dim\tL=6$ and $\h_p\cap\h_q=0$, hence the direct sum.
\end{proof}

A pair $(\tL,\h)$ consisting of a Lie algebra and a subalgebra is \emph{effective} if $\h$ contains no nonzero ideal of $\tL$.

\begin{proposition}\label{pair01}
Let $\tL$ be a six-dimensional real Lie algebra and $\h$ a three-dimensional subalgebra containing no nonzero ideal of $\tL$. Then the effective local homogeneous action associated with $(\tL,\h)$ is locally sharply doubly transitive if and only if some element $g$ of a connected Lie group integrating $\tL$ satisfies
\begin{equation}\label{pairdet01}
\tL=\h\dotplus\operatorname{Ad}(g)\h.
\end{equation}
\end{proposition}
\begin{proof}
Integrating the algebra and subalgebra locally gives a local coset space of dimension three. The kernel of the infinitesimal action is the largest ideal of $\tL$ contained in $\h$, so the action is effective. The isotropy subalgebras at the identity coset and its image are $\h$ and $\operatorname{Ad}(g)\h$. Apply Theorem~\ref{criterion01}. Even if $g$ lies outside the chosen chart, the analytic determinant below, being nonzero somewhere on a connected group, cannot vanish identically in any neighborhood of the identity. Thus we can choose a regular pair in the local model.
\end{proof}

We call an effective pair $(\tL,\h)$ satisfying \eqref{pairdet01} \emph{admissible}. A plane $L=\h\cap\mathfrak n$ is admissible if it arises from such a pair with nilradical $\mathfrak n$.

Fix bases of $\tL$ and $\h$, writing the latter as $u_1,u_2,u_3$. Condition~\eqref{pairdet01} means that the determinant with columns $u_i$ followed by $\operatorname{Ad}(g)u_i$ is nonzero. Regular pairs form an open set. On a connected common domain of analytic vector fields this set, if nonempty, is dense in the square of the domain by analytic continuation.

\subsection{A finite test for complementarity}\label{ext21}
We can test \eqref{pairdet01} directly from the structure constants. Let $V=\Lambda^3\tL$, $\omega=u_1\wedge u_2\wedge u_3$, and let $\rho$ be the differential of $\Lambda^3\operatorname{Ad}$. Thus
\[
\begin{aligned}
 \rho(X)(u\wedge v\wedge w)
 &= [X,u]\wedge v\wedge w+u\wedge[X,v]\wedge w\\
 &\quad +u\wedge v\wedge[X,w].
\end{aligned}
\]
Set $V_0=\R\omega$ and $V_{j+1}=V_j+\sum_{i=1}^6\rho(e_i)V_j$ for any basis $(e_i)$ of $\tL$. For $j\ge0$ put $P_j(X)=\omega\wedge\rho(X)^j\omega/j!$. Let $\nu(\tL,\h)$ be the least $j$ such that $P_j\not\equiv0$, with $\min\varnothing=\infty$.

\begin{lemma}\label{cyclic21}
Let $\dim\tL=6$ and let $\h\subset\tL$ be a three-dimensional subalgebra. Then the existence of an element of the connected integrating group satisfying \eqref{pairdet01} is equivalent to each of the following conditions.
\begin{enumerate}
\item $\omega\wedge V_{19}\ne0$.
\item At least one of the homogeneous polynomials $P_3,P_5,\ldots,P_{19}$ with values in $\Lambda^6\tL$ is not identically zero.
\end{enumerate}
Moreover, $\nu(\tL,\h)=\min\{j:\omega\wedge V_j\ne0\}$.
\end{lemma}
\begin{proof}
Equality of two consecutive subspaces implies invariance and hence stabilization. Since $\dim V=20$, the space $V_{19}$ is invariant. It is the smallest invariant subspace containing $\omega$. By connectedness, invariance under the Lie algebra is equivalent to invariance under the group. Thus $V_{19}$ is the linear span of the orbit of $\omega$. Left exterior multiplication by $\omega$ vanishes on this span exactly when it vanishes on the orbit, proving the first equivalence.

Modulo $V_{j-1}$ the product $\rho(X_1)\cdots\rho(X_j)\omega$ is symmetric in the $X_i$. Interchanging adjacent factors replaces their product in the difference by a single operator $\rho([X_i,X_{i+1}])$. Polarization over $\R$ now shows that $V_j$ is spanned by $\rho(X)^i\omega$ for $0\le i\le j$. Hence $\omega\wedge V_j=0$ if and only if $P_0,\ldots,P_j$ vanish identically. This proves the formula for $\nu$.

In exponential coordinates,
\[
 f_X(t)=\omega\wedge(\Lambda^3\operatorname{Ad}(\exp tX))\omega
 =\omega\wedge\exp(t\rho(X))\omega
 =\sum_{j\ge0}t^j P_j(X).
\]
Subtracting the original columns from their three transforms gives three columns of order $O(t)$, so $\nu\ge3$. Applying the inverse transformation to both factors and interchanging the two trivectors gives
\[
 f_X(-t)=-\exp(-t\operatorname{tr}(\operatorname{ad}X))f_X(t).
\]
Comparison of leading terms shows that every finite $\nu$ is odd. The nine polynomials listed above therefore suffice.
\end{proof}
A change of basis of $\h$ multiplies all coefficients by the same nonzero scalar. An isomorphism of pairs induces an invertible linear change of $X$ and an isomorphism of the top exterior powers. Thus $\nu$ is an invariant of the pair.

\subsection{Equivalence of local actions}
Let local Lie groups $T,T'$ act on $M,M'$, respectively. The actions are equivalent if there exist a local isomorphism $\alpha:T\to T'$ and a local analytic diffeomorphism $F:M\to M'$ such that
\begin{equation}\label{action-equivalence02}
 F(g(x))=\alpha(g)(F(x))
\end{equation}
wherever both sides are defined. Fixing the parameter group and requiring $\alpha=\mathrm{id}$ gives a finer relation. Condition~\eqref{action-equivalence02} allows outer automorphisms of the parameter group. See \cite{mikh89,goroni,doubrov}.

\begin{proposition}\label{equiv-pair02}
Let $(\tL,\h)$ and $(\tL',\h')$ be effective pairs defining locally transitive analytic actions. Then the actions are locally equivalent if and only if there is a Lie algebra isomorphism $\beta:\tL\to\tL'$ with $\beta(\h)=\h'$.
\end{proposition}
\begin{proof}
Differentiating \eqref{action-equivalence02} gives an isomorphism taking the isotropy subalgebra at a point to that at its image. The orbits generated by local flows are open, so connectedness gives a single orbit. Thus the isotropy subalgebras at any two points are conjugate, and an inner automorphism accounts for the choice of base point. Conversely, $\beta$ integrates locally to a group isomorphism taking the local subgroup of $\h$ to that of $\h'$. The induced map of local coset spaces satisfies \eqref{action-equivalence02}.
\end{proof}
For fixed $\tL$ we must therefore classify isotropy subalgebras under the full group $\Aut(\tL)$. Equivalence preserves regularity. For example, Theorem~\ref{filiform13} gives three actions $R_3$--$R_5$ of one abstract algebra with distinct isotropy subalgebras. In the nilradical $\mathfrak n=A_{4,1}$ with $[e_1,e_2]=e_3$, $[e_1,e_3]=e_4$, the lines $L=\h\cap\mathfrak n$ are generated by $e_1,e_2,e_3$, respectively. The ranks of the corresponding adjoint operators on $\mathfrak n$ are two, one, and one. The third line lies in $[\mathfrak n,\mathfrak n]$, whereas the second does not. These properties are invariant because the nilradical and its derived algebra are characteristic. The three actions remain inequivalent under arbitrary isomorphisms of the parameter groups.

\paragraph{Notation.}
The numbers 3.1--3.5 denote the following isotropy types. Types 3.1 and 3.2 are the abelian and Heisenberg algebras. Types 3.3, 3.4, and 3.5 are $\R^2\rtimes\R$ with respective operators
\[
 \operatorname{diag}(1,p)\quad(-1\le p\le1),\qquad
 \begin{pmatrix}1&1\\0&1\end{pmatrix},\qquad
 \begin{pmatrix}p&-1\\1&p\end{pmatrix}\quad(p\ge0).
\]
For type 3.3 order the weights so that $|w_1|\ge|w_2|$ and set $p=w_2/w_1$. The notation $A_{4,1}$ and $A_{5,k}$ follows Tables~I and~II of \cite{patera76}. We specify the bases separately.

\section{Main results and explicit transformation formulas}\label{summary17}
The following tables list 26 families of local actions. We denote the families with nonsolvable Lie algebra by \seriesid{N1},\ldots,\seriesid{N7} and those with solvable Lie algebra by \seriesid{R1},\ldots,\seriesid{R19}. The subscript numbers the families within each part of the list. A family may contain several equivalence classes.

\begin{theorem}\label{main07}
Let a real local Lie group $T$ act effectively, locally transitively and analytically on a connected three-dimensional real analytic manifold $M$. Suppose that for some $p,q\in M$ the map $g\mapsto(gp,gq)$ is a local diffeomorphism at the identity. Then the germ of the action is locally equivalent in the sense of \eqref{action-equivalence02} to exactly one normalized representative of the families \seriesid{N1}--\seriesid{N7}, \seriesid{R1}--\seriesid{R19} in the tables below. The normalizations are given in Theorem~\ref{nonres-main13} for the nonsolvable families and in the tables, subject to \eqref{proj06} and \eqref{matrix-canon06}, for the solvable families. Conversely, every such representative satisfies these hypotheses.

The complete list of class parameters is as follows.
\begin{itemize}
\item In \seriesid{N3} we have $k\in\R\setminus\{0\}$. In \seriesid{R7}, \seriesid{R13} and \seriesid{R16} the respective parameters $A,g,b$ range over $\R$.
\item In \seriesid{R6} we have $(A,B)\in\R^2$. Both forms $B_0,E_0$ vanish, except that $B_0$ may be nonzero at $(1,0)$ and $E_0$ may be nonzero at $(-1,1)$. Representatives are given in \eqref{proj06}.
\item In \seriesid{R8} choose a matrix $A$ from \eqref{matrix-canon06}. Take $b_0$ to be the zero class or, if $1$ is an eigenvalue, the unique normalized representative of the nonzero classes in $\R^2/(A-I)\R^2$ under the action of the centralizer of $A$.
\item In \seriesid{R9} and \seriesid{R10} we have $b\in\R$ and $\varepsilon=0$. We also allow $\varepsilon=1$ at $b=-2$ and $b=-1$, respectively.
\end{itemize}
Each of the remaining eighteen families consists of a single class.
\end{theorem}
The proof concludes in Section~\ref{complete21}. Theorem~\ref{criterion01} forces the dimension to be six. Theorems~\ref{nonres-main13} and~\ref{solvable-list06} classify the nonsolvable and solvable effective pairs, respectively. Solvability distinguishes these two parts of the list. Within the nonsolvable part we use the isomorphism type of the radical, its module structure and the invariants in \eqref{diag-h13}. Within the solvable part we use the invariants of effective pairs in Section~\ref{unique-int11}. Sections~\ref{nonres-finite07} and~\ref{finite-to-pairs06} verify that the finite transformations realize the required pairs.

\par\medskip\noindent\leavevmode\phantomsection\label{nav:params}\textbf{Notation in the tables.} Each row distinguishes \emph{class parameters}, fixed for a given realization, from \emph{group parameters}, which vary with the group element. We write \emph{none} when there are no class parameters. Each transformation depends on six independent real parameters. This count includes the effects of the constraint $ad-bc=1$ and of complex, vector and polynomial coefficients. The auxiliary expressions $j,P,M,J,R,S$ and the logarithms of the scale factors introduce no additional parameters. Notation is local to each row. We order the coordinates as $(x,y,z)$ throughout. In the proof for \seriesid{R3} we write $(u,v,w)=(x,y,z)$, and for \seriesid{R6} and \seriesid{R7} we write $(v,w,z)=(x,y,z)$. Some formulas combine two real coordinates into a complex variable or a vector.

\subsection{Nonsolvable groups (\seriesid{N1}--\seriesid{N7})}\label{forms:nonres}

In the following table let $f(x)=(ax+b)/(cx+d)$, $j=cx+d$, $ad-bc=1$, $j>0$, $P=p+qx$ and $s>0$. In \seriesid{N7} put $f_B(x)=(B_{11}x+B_{12})/(B_{21}x+B_{22})$, where $B\in GL^+(2,\R)$ and $B_{21}x+B_{22}\ne0$, and set $v=(y,z)^{\mathsf T}$. For the proof and the types of radicals see Theorem~\ref{nonres-main13}.
\begin{longtable}{>{\raggedright\arraybackslash}p{16mm}|>{\raggedright\arraybackslash}p{91mm}|>{\raggedright\arraybackslash}p{27mm}}
No. & Transformations & Isotropy type\\\hline\endfirsthead
No. & Transformations (continued) & Isotropy type\\\hline\endhead
\modelrow{N1} & $x'=f(x)$, $y'=(y+P)/j$, $z'=z+r-\ln j$\modelparams{none}{$a,b,c,d,p,q,r$; $ad-bc=1$} & 3.3, $p=1/2$\\\hline
\modelrow{N2} & $x'=f(x)$, $Y=y+P$, $y'=Y/j$, $z'=z+r+qy+qP/2-\ln j-cY^2/(2j)$\modelparams{none}{$a,b,c,d,p,q,r$; $ad-bc=1$} & 3.3, $p=1/2$\\\hline
\modelrow{N3} & $x'=f(x)$, $y'=s(y+P)/j$, $z'=z+\ln s-k\ln j$\modelparams{$k\in\R\setminus\{0\}$}{$a,b,c,d,p,q,s$; $ad-bc=1$} & 3.3, weights $(1+k,2)$\\\hline
\modelrow{N4} & $x'=f(x)$, $y'=s(y+P+e^z\ln j)/j$, $z'=z+\ln s-\ln j$\modelparams{none}{$a,b,c,d,p,q,s$; $ad-bc=1$} & 3.4\\\hline
\modelrow{N5} & $x'=f(x)$, $y'=s(y+P+ce^z/j)/j$, $z'=z+\ln s-3\ln j$\modelparams{none}{$a,b,c,d,p,q,s$; $ad-bc=1$} & 3.3, $p=1/2$\\\hline
\modelrow{N6} & $x'=f(x)$, $y'=sy+p$, $z'=z+r-\ln j$\modelparams{none}{$a,b,c,d,s,p,r$; $ad-bc=1$} & 3.3, $p=0$\\\hline
\modelrow{N7} & $x'=f_B(x)$, $v'=Bv+b_0$\modelparams{none}{$B\in GL^+(2,\R)$, $b_0\in\R^2$} & 3.3, $p=0$\\\hline
\end{longtable}

\subsection{Solvable groups (\seriesid{R1}--\seriesid{R19})}\label{forms:solv}

All real scale factors are positive, as we consider connected realizations. All other free real coefficients are arbitrary. We write $\mathfrak n$ for the nilradical of the full Lie algebra. Where two weights $(w_1,w_2)$ are given, the isotropy subalgebra has type 3.3. The parameter $p$ is the weight of smaller absolute value divided by the weight of larger absolute value. If $|w_1|=|w_2|\ne0$, either order gives the same ratio.

For \seriesid{R6} write $B_0=B_0(\ln r,\ln s)$ and $E_0=E_0(\ln r,\ln s)$, where $B_0,E_0$ are linear forms. The symbols $A,B$ denote two constants. We require $B_0=0$ unless $(A,B)=(1,0)$, and $E_0=0$ unless $(A,B)=(-1,1)$. The class fixes the forms themselves, independently of their values at any particular $r,s$. By Theorem~\ref{heis4-13}, admissible nonzero forms are taken up to multiplication by a nonzero scalar. A complete set of distinct representatives is given in \eqref{proj06}. In \seriesid{R7}, the parameter $A$ is an arbitrary constant. In \seriesid{R8} we take $w,v,d_0\in\R^2$, a real two-by-two matrix $A$, a representative $b_0$ of a class in $\R^2/(A-I)\R^2$, and $r>0$. We use the notation
\[
 M=r\exp((\ln r)A),\qquad J=\int_0^{\ln r}\exp(t(I-A))b_0\,dt.
\]
The matrix $A$ is defined up to similarity. If the cokernel of $A-I$ is nonzero, there are two possibilities for $b_0$ up to equivalence, zero and nonzero (Theorem~\ref{A51-13}). Distinct representatives are given in \eqref{matrix-canon06} and the paragraph that follows.
For the forms $B_0,E_0$ at the exceptional parameter values above, we take the following representatives, with $t=\ln r$ and $u=\ln s$:
\begin{equation}\label{proj06}
0,\qquad (t,u)\longmapsto t+\xi u\ (\xi\in\R),\qquad (t,u)\longmapsto u.
\end{equation}
The canonical matrices $A$ for \seriesid{R8} are
\begin{equation}\label{matrix-canon06}
\begin{pmatrix}\lambda&0\\0&\mu\end{pmatrix}\ (\lambda\le\mu),\qquad
\begin{pmatrix}\lambda&1\\0&\lambda\end{pmatrix},\qquad
\begin{pmatrix}\alpha&-\beta\\\beta&\alpha\end{pmatrix}\ (\beta>0).
\end{equation}
When $1$ is an eigenvalue, we represent the nonzero class $b_0$ by the corresponding coordinate vector (the second vector for a Jordan block). For $A=I$ we use the first vector.
\begin{longtable}{>{\raggedright\arraybackslash}p{16mm}|>{\raggedright\arraybackslash}p{91mm}|>{\raggedright\arraybackslash}p{27mm}}
No. & Transformations & Isotropy type\\\hline\endfirsthead
No. & Transformations (continued) & Isotropy type\\\hline\endhead
\modelrow{R1} & $x'=r_1x+b_1$, $y'=r_2y+b_2$, $z'=r_3z+b_3$; $\dim\mathfrak n=3$, Theorem \ref{nil3-13}\modelparams{none}{$r_i,b_i$ ($i=1,2,3$)} & 3.1\\\hline
\modelrow{R2} & $x'=rx+b$, $w'=sw+c$, $w=y+iz$, $s,c\in\mathbb C$, $s\ne0$; Theorem \ref{nil3-13}\modelparams{none}{$r,b\in\R$, $s,c\in\mathbb C$} & 3.1\\\hline
\modelrow{R3} & $x'=bx+p$, $y'=aby+t_0bx+q$, $z'=a^2bz+t_0aby+t_0^2bx/2+r_0$; $L=\R e_1$, \eqref{filiform-1-13}\modelparams{none}{$a,b,p,q,r_0,t_0$} & 3.3, $p=0$\\\hline
\modelrow{R4} & $x'=ax+t_0$, $y'=aby+q-px'$, $z'=a^2bz+r_0-qx'+p(x')^2/2$; $L=\R e_2$, \eqref{filiform-2-13}\modelparams{none}{$a,b,t_0,p,q,r_0$} & 3.3, $p=0$\\\hline
\modelrow{R5} & $x'=ax+t_0$, $y'=by+p$, $z'=a^2bz+r_0-qx'+p(x')^2/2$; $L=\R e_3$, \eqref{filiform-3-13}\modelparams{none}{$a,b,t_0,p,q,r_0$} & 3.3, $p=0$\\\hline
\modelrow{R6} & $x'=rx+p$, $y'=sy+q$, $z'=r^{A+1}s^B z+r^2 B_0x^2/2+sE_0y+tx+h_0$; $\mathfrak n=\mathfrak h_3\oplus\R$, \eqref{heis4finite13a}\modelparams{$A,B;\ B_0,E_0$ (as above)}{$r,s,p,q,t,h_0$} & 3.1 if $A=B=0$; otherwise 3.3, $p=0$\\\hline
\modelrow{R7} & $x'=rx+p$, $y'=r(y+\eta x)+q$, $z'=r^{A+1}e^\eta z+tx+h_0$; \eqref{heis4finite13b}\modelparams{$A\in\R$}{$r,\eta,p,q,t,h_0$} & 3.3, $p=0$\\\hline
\modelrow{R8} & $x'=rx+c_0$, $w'=Mw-x^2MJ/2+xv+d_0$, $w=(y,z)^{\mathsf T}$; $\mathfrak n=A_{5,1}$, \eqref{A51finite13}\modelparams{$A,b_0$ (normalized as above)}{$r,c_0,v,d_0$ ($v,d_0\in\R^2$)} & $\R^2\rtimes_A\R$\\\hline
\end{longtable}

In rows \seriesid{R9}--\seriesid{R12}, let $P_k$ be an arbitrary polynomial of degree at most $k$, and put $t=\ln r$ and $I(P)(x)=\int_0^x P(s)\,ds$. In \seriesid{R9} and \seriesid{R10} the parameter $b$ is arbitrary. In \seriesid{R9} we have $\varepsilon=0$ unless $b=-2$, and in \seriesid{R10} we have $\varepsilon=0$ unless $b=-1$. In the respective exceptional cases we allow $\varepsilon\in\{0,1\}$. All four families occur in Theorem~\ref{A52-14}.
\begin{longtable}{>{\raggedright\arraybackslash}p{16mm}|>{\raggedright\arraybackslash}p{91mm}|>{\raggedright\arraybackslash}p{27mm}}
No. & Transformations & Isotropy type\\\hline\endfirsthead
No. & Transformations (continued) & Isotropy type\\\hline\endhead
\modelrow{R9} & $x'=rx+a$, $y'=r^{b+2}y+P_2(x)-\varepsilon t$, $z'=r^{b+3}z-r I(P_2)(x)+d_0$; \eqref{A52finite34}\modelparams{$b,\varepsilon$ (as above)}{$r,a,P_2,d_0$} & 3.3, weights $(b+1,b)$\\\hline
\modelrow{R10} & $x'=rx+a$, $y'=r^{b+1}y+p+qx-\varepsilon t$, $z'=r^{b+3}z+r^2(px^2/2+qx^3/6)+mx+d_0$; \eqref{A52finite24}\modelparams{$b,\varepsilon$ (as above)}{$r,a,p,q,m,d_0$} & 3.3, weights $(b+2,b)$\\\hline
\modelrow{R11} & $x'=rx+a$, $y'=r^3y+P_2(x)+r^3x^3t/6$, $z'=r^4z-rI(P_2)(x)+d_0-r^4x^4t/24$; \eqref{A52finite34}\modelparams{none}{$r,a,P_2,d_0$} & 3.3, $p=1/2$\\\hline
\modelrow{R12} & $x'=rx+a$, $y'=r^2y+p+qx-r^2x^2t/2$, $z'=r^4z+r^2(px^2/2+qx^3/6)+mx+d_0-r^4x^4t/24$; \eqref{A52finite24}\modelparams{none}{$r,a,p,q,m,d_0$} & 3.3, $p=1/3$\\\hline
\end{longtable}

For \seriesid{R13}--\seriesid{R15} we use the following common formulas from Theorem~\ref{finite41-17}, denoted by $\mathcal F_{g,\varepsilon,\delta}$:\phantomsection\label{forms:F14}
\[
\begin{aligned}
 x'&=rx+a,\quad y'=Ry+px+b-\varepsilon r^2tx^2/2,\\
 z'&=Sz+aRy/2+qx+c-(a\varepsilon/4+\delta/2)r^2tx^2-\varepsilon r^3tx^3/12,\\
 &t=\ln r,\quad R=r^{1+g},\quad S=r^{2+g}.
\end{aligned}
\]
For \seriesid{R16}--\seriesid{R18} we use the following common formulas from Theorem~\ref{finite55-17}, denoted by $\mathcal G_{b,\varepsilon,\delta}$:\phantomsection\label{forms:G14}
\[
\begin{aligned}
 x'&=rx+a,\quad y'=Ry+px+d,\\
 z'&=Sz+(Rp/r-\delta rt)y+\varepsilon r^2tx^2/2+qx+c,\\
 &t=\ln r,\quad R=r^{1+b},\quad S=r^{1+2b}.
\end{aligned}
\]
\begin{longtable}{>{\raggedright\arraybackslash}p{16mm}|>{\raggedright\arraybackslash}p{91mm}|>{\raggedright\arraybackslash}p{27mm}}
No. & Transformations & Isotropy type\\\hline\endfirsthead
No. & Transformations (continued) & Isotropy type\\\hline\endhead
\modelrow{R13} & \hyperref[forms:F14]{$\mathcal F_{g,0,0}$}, $g\in\R$\modelparams{$g\in\R$}{$r,a,p,b,q,c$} & 3.3, weights $(g,g+1)$\\\hline
\modelrow{R14} & \hyperref[forms:F14]{$\mathcal F_{1,1,0}$}\modelparams{none}{$r,a,p,b,q,c$} & 3.3, $p=1/2$\\\hline
\modelrow{R15} & \hyperref[forms:F14]{$\mathcal F_{0,0,1}$}\modelparams{none}{$r,a,p,b,q,c$} & 3.3, $p=0$\\\hline
\modelrow{R16} & \hyperref[forms:G14]{$\mathcal G_{b,0,0}$}, $b\in\R$\modelparams{$b\in\R$}{$r,a,p,d,q,c$} & 3.1 if $b=0$; otherwise 3.3, $p=1/2$\\\hline
\modelrow{R17} & \hyperref[forms:G14]{$\mathcal G_{1/2,1,0}$}\modelparams{none}{$r,a,p,d,q,c$} & 3.3, $p=1/2$\\\hline
\modelrow{R18} & \hyperref[forms:G14]{$\mathcal G_{0,0,1}$}\modelparams{none}{$r,a,p,d,q,c$} & 3.2\\\hline
\modelrow{R19} & $x'=rx+a$, $y'=r^3y-trx+u$, $z'=r^5z+tr^3y-tr^3x^3/6+ur^2x^2/2+vx+w$; \eqref{A56finite14}\modelparams{none}{$r,a,t,u,v,w$} & 3.3, $p=1/2$\\\hline
\end{longtable}
In \seriesid{R6} and \seriesid{R7} the coefficient $t$ is free. In \seriesid{R19}, too, $t$ is an independent real coefficient and need not equal $\ln r$. In \seriesid{R9}--\seriesid{R18} we have $t=\ln r$.

\subsection{Regular pairs for all models}\label{regular08}
Let $p=(x_1,y_1,z_1)$, $q=(x_2,y_2,z_2)$, $d_x=x_2-x_1$, $d_y=y_2-y_1$ and $d_z=z_2-z_1$. In \seriesid{R2} the complex coordinate is $y+iz$. For \seriesid{R3}, \seriesid{R6} and \seriesid{R7} we use the notation of the tables. The correspondence with the notation of the proofs is given above the tables.
\begin{theorem}\label{regular-thm08}
Let the action belong to one of the families in Section~\ref{summary17}. Then the pair $(p,q)$ is regular if and only if the corresponding expression in the following table is nonzero.
\end{theorem}
\begin{center}\small
\begin{tabular}{p{50mm}|p{80mm}}
Family & Expression\\\hline
\seriesid{N1}--\seriesid{N5} & $d_x$\\
\seriesid{N6}, \seriesid{R5}, \seriesid{R6} & $d_xd_y$\\
\seriesid{N7} & $d_x(d_y-x_1d_z)(d_y-x_2d_z)$\\
\seriesid{R1} & $d_xd_yd_z$\\
\seriesid{R2} & $d_x(d_y^2+d_z^2)$\\
\seriesid{R3} & $d_x(2d_xd_z-d_y^2)$\\
\seriesid{R4} & $d_x(2d_z+(y_1+y_2)d_x)$\\
\seriesid{R7}--\seriesid{R19} & $d_x$
\end{tabular}
\end{center}
\begin{proof}
Differentiate the transformations at the identity and form the $6\times6$ matrix of values of the six vector fields at $p,q$. Up to a nonzero constant factor, the determinant is $d_x^3$ for \seriesid{N1}--\seriesid{N5} and $d_x^2d_y$ for \seriesid{N6}, \seriesid{R5}--\seriesid{R6}. For \seriesid{N7} and \seriesid{R1}--\seriesid{R3} it equals the expression in the table up to the same convention. It is proportional to $d_x^2(2d_z+(y_1+y_2)d_x)$ for \seriesid{R4}, to $d_x^5$ for \seriesid{R9} and \seriesid{R11}, and to $d_x^3$ in the remaining rows. For \seriesid{N3} the constant factor contains $k\ne0$. For example, in \seriesid{R3} three vector fields are constant, so the determinant reduces to that of the differences of the other three fields. Taking them in the order $(y\partial_y+2z\partial_z,x\partial_x+y\partial_y+z\partial_z,x\partial_y+y\partial_z)$, we obtain
\[
\det\begin{pmatrix}0&d_x&0\\d_y&d_y&d_x\\2d_z&d_z&d_y\end{pmatrix}
=d_x(2d_xd_z-d_y^2).
\]
The other cases are similar. For \seriesid{N7}, after eliminating translations, the difference of the two slopes and the two components of the displacement vector along the given directions yield the three factors of the determinant. For \seriesid{R4}, direct differentiation gives $d_x^2(2d_z+(y_1+y_2)d_x)/2$ up to sign. Theorem~\ref{criterion01} shows that the listed conditions are necessary and sufficient.
\end{proof}
\begin{remark}
The connected components of the set of regular pairs are the orbits of the pseudogroup of local flows on this set. Indeed, each orbit is open by Theorem~\ref{criterion01}, and the flows preserve regularity and the connected component. Thus each component is partitioned into open orbits and hence is a single orbit. An arbitrary integrating group need not act freely on an entire orbit. Discrete stabilizers require separate analysis.
\end{remark}

\subsection{Effective pairs and their isotropy subalgebras}\label{pair-summary11}
The following table lists the full Lie algebras or their nilradicals and the corresponding isotropy subalgebras. The cited theorems specify the brackets and normalized derivations. In the nonsolvable case $E,H,U,V,Z,T,Z_0$ refer to the abstract basis in Section~\ref{nonres13}. In the solvable case $D,D_1,D_2$ denote complementary generators of the relevant extension. Section~\ref{nonres-finite07} gives the changes of basis relating this notation to the vector fields.
\begin{longtable}{p{21mm}|p{49mm}|p{58mm}}
Family & Algebra or nilradical & Isotropy and proof\\\hline\endfirsthead
Family & Algebra or nilradical & Isotropy (continued)\\\hline\endhead
\leavevmode\phantomsection\label{pair:N1}\label{pair:N2}\seriesid{N1}--\seriesid{N2} & $\mathfrak{sl}_2\ltimes(W\oplus\R Z)$; $[U,V]=0$ or $Z$, respectively & $\langle U,E,H+Z\rangle$; formula~\eqref{borellift13}\\
\leavevmode\phantomsection\label{pair:N3}\label{pair:N4}\label{pair:N5}\seriesid{N3}--\seriesid{N5} & $\mathfrak{gl}_2\ltimes W$ & $\langle U,H+kZ+AV,E+BV\rangle$; formula~\eqref{diag-h13}\\
\leavevmode\phantomsection\label{pair:N6}\seriesid{N6} & $\mathfrak{sl}_2\oplus\mathfrak{aff}(\R)\oplus\R$ & $\langle T,E,H+Z_0\rangle$; Theorem~\ref{nonres-main13}\\
\leavevmode\phantomsection\label{pair:N7}\seriesid{N7} & $\mathfrak{gl}_2\ltimes W$ & $\langle H,E,Z\rangle$; Theorem~\ref{nonres-main13}\\
\leavevmode\phantomsection\label{pair:R1}\label{pair:R2}\seriesid{R1}--\seriesid{R2} & $\mathfrak n=\R^3$ & Abelian complement; Theorem~\ref{nil3-13}\\
\leavevmode\phantomsection\label{pair:R3}\label{pair:R4}\label{pair:R5}\seriesid{R3}--\seriesid{R5} & $A_{4,1}$ & $\langle e_i,D_1,D_2\rangle$, $i=1,2,3$; Theorem~\ref{filiform13}\\
\leavevmode\phantomsection\label{pair:R6}\label{pair:R7}\seriesid{R6}--\seriesid{R7} & $\mathfrak h_3\oplus\R$ & $\langle U,D_1,D_2\rangle$; Theorem~\ref{heis4-13}\\
\leavevmode\phantomsection\label{pair:R8}\seriesid{R8} & $A_{5,1}$ & $\langle U_1,U_2,H\rangle$; Theorem~\ref{A51-13}\\
\leavevmode\phantomsection\label{pair:R9}\label{pair:R10}\label{pair:R11}\label{pair:R12}\seriesid{R9}--\seriesid{R12} & $A_{5,2}$ & $L_{34}$ or $L_{24}$ and a normalized lift $H$; Theorem~\ref{A52-14}\\
\leavevmode\phantomsection\label{pair:R13}\label{pair:R14}\label{pair:R15}\seriesid{R13}--\seriesid{R15} & $A_{4,1}\oplus\R$ & $\langle u,v,D\rangle$; Theorem~\ref{norm41-16}\\
\leavevmode\phantomsection\label{pair:R16}\label{pair:R17}\label{pair:R18}\seriesid{R16}--\seriesid{R18} & $A_{5,5}$ & $\langle u,v,D\rangle$; Theorem~\ref{norm55-16}\\
\leavevmode\phantomsection\label{pair:R19}\seriesid{R19} & $A_{5,6}$ & $\langle e_2,e_4,D\rangle$; Theorem~\ref{A56-14}\\\hline
\end{longtable}
Theorem~\ref{nilfilter13}, Lemma~\ref{2stepfilter13} and Theorem~\ref{A53-14} exclude all other types of nilradicals. We include both decomposable and indecomposable extensions.

\section{Effective pairs for six-dimensional nonsolvable actions}\label{nonres13}
We derive the nonsolvable effective pairs from the Levi--Mal'cev decomposition~\cite{levi,malcev}, the action of a Levi subalgebra on the radical and the requirement that the isotropy subalgebras be complementary. Proposition~\ref{equiv-pair02} then gives the classification of actions.

\subsection{Nonsolvable effective pairs}
\begin{theorem}\label{nonres-main13}
Let a six-dimensional nonsolvable real Lie algebra act effectively, transitively and analytically on a three-dimensional manifold. Suppose the local action is locally sharply doubly transitive. Then, up to local equivalence, it belongs to one of the seven families \seriesid{N1}--\seriesid{N7} in the table. Family \seriesid{N3} has a parameter $k\ne0$.
\end{theorem}
For \seriesid{N1}--\seriesid{N5} we may take $(0,0,0),(1,0,0)$ as a regular pair, and for \seriesid{N6}--\seriesid{N7} we may take $(0,0,0),(1,1,0)$.

\subsection{The semisimple quotient and its representation}
\begin{lemma}\label{rad6-13}
Let $\tL$ be the six-dimensional nonsolvable Lie algebra of an effective locally sharply doubly transitive action, and let $\h$ be an isotropy subalgebra. Then $\tL=\mathfrak s\ltimes\mathfrak r$, where $\mathfrak s\simeq\mathfrak{sl}(2,\R)$, $\dim\mathfrak r=3$, and the image of $\h$ in $\mathfrak s$ is a two-dimensional Borel subalgebra $\mathfrak b$. In particular, $\dim(\h\cap\mathfrak r)=1$.
\end{lemma}
\begin{proof}
Let $\h'=\operatorname{Ad}(g)\h$ be the isotropy subalgebra at the second point of a regular pair. The evaluation criterion gives $\tL=\h\dotplus\h'$. Recall the dimension argument. A complex simple algebra of rank $r\ge2$ has at least $r+1$ positive roots, since the sum of two adjacent simple roots is also a root. Thus its dimension is at least $3r+2\ge8$. The simple algebra of rank one is $\mathfrak{sl}_2(\mathbb C)$. Hence if $\tL$ is semisimple, then $\tL_{\mathbb C}\simeq\mathfrak{sl}_2(\mathbb C)\oplus\mathfrak{sl}_2(\mathbb C)$. The same argument rules out dimensions $4,5$ for a nonzero Levi subalgebra. Consider the projections of $\h_{\mathbb C}$ onto the simple factors. If one projection is surjective, $\h_{\mathbb C}$ is either a simple ideal or the graph of an automorphism. Effectiveness rules out an ideal. A graph meets every conjugate graph nontrivially since every automorphism of $\mathfrak{sl}_2(\mathbb C)$ fixes a nonzero vector. Indeed, it is conjugation by some $P\in GL(2,\mathbb C)$, and the matrix $P-\frac12\operatorname{tr}(P)I$, if nonzero, belongs to $\mathfrak{sl}_2(\mathbb C)$ and is fixed. If $P$ is scalar, the automorphism is the identity. If both projections are proper, their dimensions are at most two. For dimensions $(2,1)$ or $(1,2)$ the subalgebra is the direct product of its projections, and the two-dimensional Borel projections meet their conjugates nontrivially. For dimensions $(2,2)$ the kernels of the projections are the one-dimensional derived ideals of the respective Borel subalgebras. Thus $\h_{\mathbb C}$ is defined in the product of two Borel subalgebras by a single linear relation between their Cartan coordinates. For a generic conjugate, the Borel subalgebras intersect in a Cartan line in each factor. Passing to the opposite Borel subalgebras reverses the signs of both normalized Cartan coordinates. The same linear relation therefore gives a nonzero element of $\h_{\mathbb C}\cap\h'_{\mathbb C}$. The determinant testing complementarity is a regular function on the complex adjoint group. It vanishes on the dense open set of elements for which the Borel subalgebras are opposite in both factors, and hence vanishes identically.

If the radical is nonzero, the Levi subalgebra has dimension three. The images of $\h,\h'$ span $\mathfrak s$, so each has dimension at least two. If the dimension is three, $\h,\h'$ are Levi subalgebras. By Mal'cev's theorem they are conjugate by $\exp(\operatorname{ad}v)$ for some $v$ in the nilradical~\cite{malcev}. Every vector in the module $\mathfrak r$ has a nonzero infinitesimal stabilizer. Indeed, the only possible dimensions of the irreducible summands after complexification are $3$, $2+1$ and $1+1+1$. In the first case the module is the adjoint module and each nonzero element commutes with itself. In the other cases the image of $S\mapsto[S,v]$ has dimension at most two. Thus the two Levi subalgebras intersect nontrivially, since a nonzero element $S$ stabilizing $v$ satisfies $[S,v]=0$ and hence $\exp(\operatorname{ad}v)S=S$. This leaves a two-dimensional image. The compact simple real algebra of dimension three has no two-dimensional subalgebra. In its cross product realization the bracket of two independent vectors is perpendicular to their plane. In $\mathfrak{sl}(2,\R)$ the centralizer of any nonzero matrix is one-dimensional. Hence a two-dimensional subalgebra is nonabelian and has a basis $H_0,E_0$ with $[H_0,E_0]=2E_0$. The relation $[H_0,E_0^2]=4E_0^2$ implies $\operatorname{tr}(E_0^2)=0$, so $E_0$ is nilpotent. Its kernel is a real line also preserved by $H_0$. By dimension the subalgebra is precisely the stabilizer of this line, a real Borel subalgebra.
\end{proof}

Fix a basis $H,E,F$ of $\mathfrak s$ with $[H,E]=2E$, $[H,F]=-2F$ and $[E,F]=H$. Set $\mathfrak b=\langle H,E\rangle$. In the standard module $W=\langle U,V\rangle$ we have $HU=U$, $HV=-V$, $EV=U$ and $FU=V$. Let $L=\h\cap\mathfrak r$.
By Weyl's theorem~\cite{weyl} the possible module structures on $\mathfrak r$ are $V_3$, $V_2\oplus V_1$ and $V_1^{\oplus3}$. If $\mathfrak r=V_3$, an equivariant bracket is either zero or defines a simple algebra. The latter is impossible for the radical. If $\mathfrak r=W\oplus\R Z$, equivariance of the bracket and the Jacobi identity give
\[
 [U,V]=\alpha Z,\qquad [Z,U]=\beta U,\quad [Z,V]=\beta V,\qquad \alpha\beta=0.
\]
Up to isomorphism we obtain an abelian radical, a Heisenberg radical and a radical with $[Z,w]=w$ for $w\in W$.

\subsection{Abelian and Heisenberg radicals}\label{proof:n12}
If $\mathfrak r=V_3$ is the adjoint module, the $\mathfrak b$-invariant line $L$ is the highest weight line $\R E_r$. Consider the lifts $H+a,E+b$ in $\h$ modulo $L$. Closure under brackets requires $(H-2)b=Ea$. Since the weights on $\mathfrak r/L$ are $0,-2$, conjugating by an element of $\exp(\mathfrak r)$ and changing the lifts gives
\[
 \h=\langle E_r,E,H+\kappa H_r\rangle.
\]
For the opposite Borel subalgebra, the conjugate isotropy subalgebra has the form $\langle F_r,F,H+\kappa H_r\rangle$ up to conjugation by the radical. Such conjugation changes the last generator only by an element of $\langle E_r,F_r\rangle$. The intersection is therefore nontrivial, ruling out this module. To justify the reduction for an arbitrary inner conjugation, observe that in all the modules under consideration the action of $\mathfrak{sl}_2(\R)$ integrates to the standard, adjoint or trivial action of $SL(2,\R)$. This action preserves the brackets in the radical, so we may use the connected semidirect product $SL(2,\R)\ltimes R$ with simply connected radical $R$. The connected isotropy subgroup projects onto the identity component $B^0$ of the upper triangular group. If the two isotropy subalgebras have distinct projections, the conjugating matrix in $SL(2,\R)$ has a nonzero lower left entry. Multiplying on both sides by upper triangular matrices with positive diagonal reduces it to one of the two Weyl representatives $\pm\left(\begin{smallmatrix}0&-1\\1&0\end{smallmatrix}\right)$. Both factors in $B^0$ lift to the isotropy subgroup. It therefore suffices to apply a Weyl representative and conjugate by the radical. The sign of the representative has no effect on the Levi factor. On the radical it can only reverse the sign on the standard module, leaving the complementarity conditions below unchanged. If the projections coincide, their sum has dimension two.

Suppose $\mathfrak r=V_2\oplus V_1$ is abelian. The line $L$ cannot be $\R Z$, an ideal of the full algebra. Thus $L=\R U$. A similar calculation on $\mathfrak r/L$ with weights $-1,0$ gives
\begin{equation}\label{borellift13}
 \h=\langle U,E,H+\kappa Z\rangle.
\end{equation}
For the Heisenberg radical with $[U,V]=Z$, the line $L$ is again noncentral. Conjugation by the radical removes its central component, giving $L=\R U$. The condition $[\h,L]\subset L$ forces the corrections to $H,E$ to lie in $\langle U,Z\rangle$. The relation $[H,E]=2E$ then eliminates the central correction to $E$. We again obtain \eqref{borellift13}.

In the abelian case, two subalgebras with opposite Borel projections and parameters $\kappa_1,\kappa_2$ intersect trivially if and only if $\kappa_1+\kappa_2\ne0$, as one sees by comparing the lifts $H+\kappa_1Z$ and $H-\kappa_2Z$ modulo $\langle U,V\rangle$. The condition is the same in the Heisenberg case. Indeed, after conjugating the second subalgebra by $\exp(aU+bV)$, we have
\[
 \operatorname{Ad}(\exp(aU+bV))H=H-aU+bV+abZ,\qquad
 \operatorname{Ad}(\exp(aU+bV))V=V+aZ.
\]
Subtracting $b(V+aZ)$ from the corresponding lift of $H$ also cancels the term $abZ$. Thus two conjugate isotropy subalgebras with opposite projections are complementary if and only if $\kappa\ne0$. In the abelian case we rescale $Z$. In the Heisenberg case the change $(U,V,Z)\mapsto(sU,sV,s^2Z)$ with $s=|\kappa|^{-1/2}$ normalizes the absolute value of the coefficient. To reverse its sign we replace $(E,F,U,Z)$ by $(-E,-F,-U,-Z)$ and leave $H,V$ unchanged. Both changes preserve the brackets. We obtain one class in each of \seriesid{N1} and \seriesid{N2}.

An explicit realization of \seriesid{N2} is given by the fields
\[
 \partial_x,\quad 2x\partial_x+y\partial_y+\partial_z,\quad x^2\partial_x+xy\partial_y+(x+y^2/2)\partial_z,
 \quad \partial_y,\quad x\partial_y+y\partial_z,\quad \partial_z .
\]
Their span is closed under brackets, the last three fields form the Heisenberg radical, and the evaluation determinant at $(0,0,0),(1,0,0)$ equals $2$ in the indicated column order. The flows of the radical give $Y=y+p+qx$ and add $r+qy+q(p+qx)/2$ to $z$. The flows of the first three fields yield the fractional linear transformation, the quotient $Y/j$ and the correction $-\ln j-cY^2/(2j)$. This proves the formula for \seriesid{N2}. The formula for \seriesid{N1} follows similarly with an abelian radical and no quadratic corrections.

{
\begin{remark}\label{heis-no-sym13}
In \seriesid{N1}--\seriesid{N6}, if $j(x_1),j(x_2)>0$, then $f(x_2)-f(x_1)=(x_2-x_1)/(j(x_1)j(x_2))$. Since $x_1\ne x_2$ for every regular pair, no such transformation interchanges its points.
\end{remark}

}

\subsection{A radical with scalar dilations}\label{proof:n3457}
Suppose $[Z,w]=w$ for $w\in W$. The full algebra is isomorphic to $\mathfrak{gl}(2,\R)\ltimes\R^2$. If $L$ is not contained in $W$, conjugation by $W$ takes $L$ to $\R Z$. The normalizer of this line is $\mathfrak s\oplus\R Z$, so $\h=\mathfrak b\oplus\R Z$. This gives \seriesid{N7}, the action of the affine group of the plane on pairs consisting of a point and a direction. The coordinate $x$ represents the line $\R(x,1)$. A pair of such configurations is regular if and only if the directions are distinct and the displacement between the points has nonzero components along both directions. The only linear map preserving both directions and this displacement is then the identity, and the translation is also uniquely determined.

If $L\subset W$, then $L=\R U$. Write the lifts as $H+kZ+A V$ and $E+lZ+B V$ modulo $U$. Closure gives $l=0$ and $(k-3)B=0$. Conjugation by $\exp(tV)$ takes $A$ to $A+(1-k)t$. Hence
\begin{equation}\label{diag-h13}
 \h=\langle U,H+kZ+A V,E+B V\rangle,
 \qquad (k-1)A=0,\quad (k-3)B=0 .
\end{equation}
For opposite Borel projections the lines $L,L'$ are independent in $W$. Comparing the lifts of $H$ modulo $W$ gives the condition $2k\ne0$. In this case the intersection is trivial, whereas for $k=0$ it is nontrivial. A nonzero $A$ (when $k=1$) or $B$ (when $k=3$) can be normalized to one by rescaling $W$. This gives \seriesid{N3}--\seriesid{N5}.

The invariance of $k$ follows because $W=[\mathfrak r,\mathfrak r]$ is characteristic. In $\tL/W=\mathfrak s\oplus\R Z$ the class of $Z$ is normalized by acting as the identity on $W$, and the Cartan coordinate $H$ by the relation $[H,E]=2E$. We also check how an arbitrary automorphism changes the corrections to the lifts. Here the nilradical is $W$, so Mal'cev's theorem expresses any automorphism as a composition of conjugation by $W$ and an automorphism preserving the Levi subalgebra. The latter acts on $\mathfrak{gl}(W)$ by conjugation by the matrix of its restriction to $W$, since $\mathfrak{gl}(W)$ acts faithfully on $W$. It also fixes $Z$, since $Z$ acts as the identity on $W$ and centralizes the Levi subalgebra, and $W$ has no nonzero invariant vectors. If $L=\R U$ is preserved, the matrix on $W$ has the form $\left(\begin{smallmatrix}p&q\\0&r\end{smallmatrix}\right)$ with $pr\ne0$. After reducing the lifts to $H,E$ this replaces $B$ by $r^2 B/p$ and $A$ by $rA+2qrB/p$. Subsequent conjugation by $W$ changes $A$ by a multiple of $1-k$ and leaves $B$ unchanged modulo $L$. For $k=1$ we have $B=0$ and the vanishing of $A$ is invariant. For $k=3$ the vanishing of $B$ is invariant. The case $L\not\subset W$ is distinguished from all three forms in \eqref{diag-h13} by the characteristic condition on $L$.

The following vector fields realize \eqref{diag-h13}:
\[
\begin{aligned}
 H&=2x\partial_x+(y-Ae^z)\partial_y+k\partial_z,\\
 E&=x^2\partial_x+(xy-Axe^z-Be^z)\partial_y+kx\partial_z,\\
 F&=-\partial_x,\quad U=-x\partial_y,\quad V=\partial_y,
 \quad Z=-y\partial_y-\partial_z.
\end{aligned}
\]
The fields $H+kZ+AV$ and $E+BV$ vanish at the origin, as does $U$. Computing the brackets under the conditions in \eqref{diag-h13} recovers $\mathfrak{sl}(2,\R)\ltimes\mathfrak r$. The flows give the common formula
\begin{equation}\label{diagfinite13}
\begin{aligned}
 x'&=f(x),\quad z'=z+\ln s-k\ln j,\\
 y'&=\frac{s}{j}\left(y+P(x)+e^z\left(A\ln j+\frac{Bc}{j}\right)\right).
\end{aligned}
\end{equation}
If $A\ne0$ then $k=1$, and if $B\ne0$ then $k=3$. One can also check the formula by composition. The logarithm $\ln j$ satisfies the additive cocycle identity for products of projective matrices, and $c/j=\partial_x\ln j$ satisfies its differentiated version with factor $1/j^2$. For distinct $x_i$, subtracting the equations for $z'_i-z_i$ determines the ratio $j(x_2)/j(x_1)$. Together with the two equations $x_i'=f(x_i)$, this ratio uniquely determines the projective matrix locally. We can then recover $s,p,q$. The brackets in the isotropy subalgebra \eqref{diag-h13} are
\[
 [H+kZ+AV,U]=(1+k)U,\qquad
 [H+kZ+AV,E+BV]=2(E+BV)-AU .
\]
These give types 3.3 and 3.4 as listed in the table.

\subsection{Direct products and completion of the proof}\label{proof:n6}
Suppose $\mathfrak s$ acts trivially on $\mathfrak r$. Every solvable three-dimensional algebra has a two-dimensional abelian ideal $W_0$. Indeed, if the derived algebra were two-dimensional and nonabelian, every derivation of it would be inner. For a basis $P,Q$ satisfying $[P,Q]=Q$, a derivation sends $P$ into $\R Q$ and $Q$ into $\R Q$, and every such operator has the form $\operatorname{ad}(aP+bQ)$. Subtracting a suitable element of the derived algebra from a complementary generator gives an element centralizing the derived algebra. The derived algebra of the full algebra would then be one-dimensional, a contradiction. If the derived algebra is one-dimensional and noncentral, its centralizer is a two-dimensional ideal. It is abelian since it contains and centralizes the derived algebra. If the derived algebra is one-dimensional and central, take its span with any independent element. In the abelian case any plane will do. Write $\mathfrak r=W_0\rtimes\R T$, $[T,w]=Dw$. The line $L$ is not an ideal of $\mathfrak r$, since it would then be an ideal of $\tL$ contained in $\h$. The corrections to the lifts of $H,E$ lie in $N_{\mathfrak r}(L)$, the normalizer of $L$. If the normalizer is one-dimensional then $\h=\mathfrak b\oplus L$ and complementarity is impossible. If $L\subset W_0$ and $L$ is not invariant under $D$, the normalizer is $W_0$. Then $\h$ and all its conjugates lie in the five-dimensional ideal $\mathfrak s\oplus W_0$ and cannot span $\tL$.

Suppose $L\not\subset W_0$. Then $N_{\mathfrak r}(L)=L\oplus\ker D$. A nontrivial lift is possible only for $\operatorname{rank}D=1$. The subalgebra $\h$ has the form $\langle L,E,H+\kappa Z_0\rangle$, where $Z_0$ spans $\ker D$. If $D$ is nilpotent, then $\operatorname{im}D=\ker D$, so $\h$ and all its conjugates again lie in a five-dimensional ideal, now $\mathfrak s\oplus(L+\ker D)$. If $D$ is not nilpotent, then $\mathfrak r\simeq\mathfrak{aff}(\R)\oplus\R$. By automorphisms we normalize $L=\R T$ and $\kappa=1$ (for $\kappa=0$ complementarity fails). Passing to the opposite Borel subalgebra and then conjugating by the exponential of a nonzero element of $\operatorname{im}D$, we find that the lines $L,L'$ are distinct and $Z_0$ does not lie in their sum. Thus the lifts $H+Z_0$ and $H-Z_0$ are distinct modulo $L+L^\prime$, and the isotropy subalgebras are complementary. This gives \seriesid{N6}. Its realization is the product of the one-dimensional affine action and the action of $\mathfrak{sl}(2,\R)\oplus\R$ on the plane with a logarithmic coordinate.

This exhausts the possibilities in Lemma~\ref{rad6-13}. Since the radical is characteristic, the Levi--Mal'cev theorem distinguishes families with different radical types or module structures. For the radical $W\rtimes\R Z$ we used the invariants in \eqref{diag-h13}. This completes the classification of effective pairs in Theorem~\ref{nonres-main13}.

\subsection{Composition of finite transformations and effective pairs}\label{nonres-finite07}\label{app:nonres}
We now verify directly that the finite transformations \seriesid{N1}--\seriesid{N7} form local groups and realize precisely the effective pairs of Theorem~\ref{nonres-main13}.

\begin{proposition}\label{nonres-composition07}
All seven families \seriesid{N1}--\seriesid{N7} are closed under composition on their common local domains and admit local inverses. For \seriesid{N1}--\seriesid{N6} we impose the positivity conditions on the denominators given in the table. For \seriesid{N7} we take matrices in $GL^+(2,\R)$.
\end{proposition}
\begin{proof}
For \seriesid{N1}--\seriesid{N6} let the maps $f_i$ be given by matrices $M_i\in SL(2,\R)$, with $j_i(x)=c_ix+d_i$ and $j_1(x),j_2(f_1(x))>0$. Use the subscript $21$ for the product $M_2M_1$ and the corresponding fractional linear transformation. Matrix multiplication and differentiation with respect to $x$ give
\begin{equation}\label{projective-cocycle07}
\begin{aligned}
 j_{21}(x)&=j_2(f_1(x))j_1(x),\\
 \frac{c_{21}}{j_{21}(x)}&=\frac{c_1}{j_1(x)}+
 \frac{1}{j_1(x)^2}\frac{c_2}{j_2(f_1(x))}.
\end{aligned}
\end{equation}

For \seriesid{N2} write the transformation as $S_fH_{P,r}$, where $P=p+qx$ and
\[
\begin{aligned}
H_{P,r}(x,y,z)&=(x,y+P,z+r+qy+qP/2),\\
S_f(x,y,z)&=\left(f(x),\frac{y}{j},z-\ln j-\frac{cy^2}{2j}\right).
\end{aligned}
\]
The identities \eqref{projective-cocycle07} give $S_{f_2}S_{f_1}=S_{f_{21}}$. Moreover,
\[
 H_{P_2,r_2}H_{P_1,r_1}=H_{P_1+P_2,\,r_1+r_2+(q_2p_1-q_1p_2)/2}.
\]
If $P'(X)=p'+q'X$ with $p'=ap-bq$ and $q'=dq-cp$, then $P'(f(x))=P(x)/j(x)$. Substituting and using $qj-cP=q'$ gives $S_f H_{P,r}=H_{P',r}S_f$. This proves closure and the existence of local inverses. The same argument applies to \seriesid{N1}, where $H$ lacks the terms $qy+qP/2$, the quadratic term in $S_f$ is absent, and the central parameters add.

For \seriesid{N3}--\seriesid{N5} use the common formula \eqref{diagfinite13}. Let $s_i>0$ and $P_i=p_i+q_ix$. Applying the second transformation after the first gives
\begin{equation}\label{n203-product07}
 s_{21}=s_2s_1,\qquad
 P_{21}(x)=P_1(x)+\frac{j_1(x)}{s_1}P_2(f_1(x)).
\end{equation}
The latter function is again affine in $x$. The coefficient of $e^z$ inside the parentheses in the second coordinate of the composite is
\[
 A\ln j_1+B\frac{c_1}{j_1}+
 j_1^{1-k}\left(A\ln j_2(f_1)+B\frac{c_2}{j_2(f_1)}\right).
\]
If $A\ne0$ then $k=1$, and the logarithmic terms add up to $A\ln j_{21}$. If $B\ne0$ then $k=3$, and the fractional terms combine according to \eqref{projective-cocycle07}. The third coordinate has the required form by the first identity in \eqref{projective-cocycle07}. We can solve \eqref{n203-product07} for $P_2$ with $M_2=M_1^{-1}$ and $s_2=1/s_1$ to obtain the local inverse.

For \seriesid{N6} the projective part $(x,z)\mapsto(f(x),z+r-\ln j)$ is closed under composition by the first identity in \eqref{projective-cocycle07}, independently of the one-dimensional affine action on $y$. Finally, in \seriesid{N7} the composite has matrix $B_2B_1$ and translation $B_2b_1+b_2$. The action on directions respects this multiplication. For a connected realization we take $\det B>0$ in a sufficiently small chart about the identity matrix. In every case the identity parameters yield the identity transformation.
\end{proof}

\paragraph{Differentiating the finite transformations.} To verify the effective pairs we use the local parametrization
\[
 M(t,a,c)=\begin{pmatrix}(1+ac)e^t&ae^{-t}\\ce^t&e^{-t}\end{pmatrix},\qquad \det M=1.
\]
Denote the partial derivatives of the finite transformations with respect to $t,a,c$ at the identity by $H,T,C$, respectively. Set $E=-C$ and $F=-T$. Then $[H,E]=2E$, $[H,F]=-2F$ and $[E,F]=H$. In \seriesid{N1}--\seriesid{N5} and \seriesid{N7} the standard module $W=\langle U,V\rangle$ satisfies $[H,U]=U$, $[H,V]=-V$, $[E,V]=U$ and $[F,U]=V$. In the first two rows $[U,V]=\eta Z$ with $\eta=0$ or $1$, and $Z$ is central. In \seriesid{N3}--\seriesid{N5} and \seriesid{N7} we have $[Z,U]=U$, $[Z,V]=V$ and $[U,V]=0$. For \seriesid{N6} the radical has a basis $T_0,V,Z$ with $[T_0,V]=V$ and $Z$ central. The Levi subalgebra commutes with the radical, so the algebra is a direct product. Here $T_0=-y\partial_y$, $V=\partial_y$ and $Z=\partial_z$.

For \seriesid{N7} we specify the signs explicitly. If $F_{ij}$ denotes the derivative of the action with respect to $B_{ij}$ at $B=I$, take
\[
\begin{aligned}
 H&=F_{11}-F_{22},& E&=-F_{21},& F&=-F_{12},\\
 U&=\partial_z,& V&=\partial_y,& Z&=-F_{11}-F_{22}.
\end{aligned}
\]
Computing the vector field brackets gives the relations above. The fields $H,E,Z$ vanish at the origin.

The following table gives the isotropy subalgebras at the origin and the determinants of the evaluation maps at regular pairs. We order the columns according to the basis $(H,E,F,U,V,Z)$, except for \seriesid{N6}, where we use $(H,E,F,T_0,V,Z)$.
\begin{center}\small
\begin{tabular}{l|l|c}
Family & Isotropy subalgebra & Determinant\\\hline
\seriesid{N1}, \seriesid{N2} & $\langle E,U,H-Z\rangle$ & $-2$\\
\seriesid{N3}--\seriesid{N5} & $\langle U,H+kZ+AV,E+BV\rangle$ & $2k$\\
\seriesid{N6} & $\langle E,H-Z,T_0\rangle$ & $-2$\\
\seriesid{N7} & $\langle H,E,Z\rangle$ & $-2$
\end{tabular}
\end{center}
In \seriesid{N1} and \seriesid{N2} the sign of $Z$ is opposite to that in \eqref{borellift13} with $\kappa=1$. For $N_1$ it suffices to replace $Z$ by $-Z$. For $N_2$ replace $(E,F,U,Z)$ by $(-E,-F,-U,-Z)$, leaving $H,V$ unchanged. Both changes are automorphisms of the corresponding algebras. For $N_6$ we put $T_0=T$ and $Z=-Z_0$. In \seriesid{N3}--\seriesid{N5} the parameters $k,A,B$ take the values specified in \eqref{diag-h13}. The second point for \seriesid{N1}--\seriesid{N5} is $(1,0,0)$, and for \seriesid{N6}--\seriesid{N7} it is $(1,1,0)$. Computing the brackets and evaluating the fields at the indicated points gives the stated effective pairs in all seven cases.

\section{Classification of solvable actions}\label{solv13}
Suppose now that $\tL$ is solvable with nilradical $\mathfrak n$. We distinguish cases according to the dimension of $\mathfrak n$, treating decomposable and indecomposable algebras together.

\begin{theorem}\label{nilfilter13}
Let $\tL$ be the six-dimensional solvable Lie algebra of an effective locally sharply doubly transitive action, let $\mathfrak n$ be its nilradical, and let $\h$ be the isotropy subalgebra. Then
\[
\begin{gathered}
 \tL=\h+\mathfrak n,\qquad 3\le\dim\mathfrak n\le5,\\
 L=\h\cap\mathfrak n,\quad \dim L=\dim\mathfrak n-3,
 \quad L\cap Z(\mathfrak n)=0.
\end{gathered}
\]
If $\mathfrak n$ is abelian, then $\dim\mathfrak n=3$. In particular, this excludes all six-dimensional nilpotent algebras and all algebras with four- or five-dimensional abelian nilradical.
\end{theorem}
\begin{proof}
At a second point forming a regular pair with the first, we have $\tL=\h\dotplus\operatorname{Ad}(g)\h$. Conjugation acts trivially on the abelianization $\tL/[\tL,\tL]$, so $\h$ projects onto it. Since the derived algebra of a solvable algebra lies in the nilradical (by Lie's and Engel's theorems), $\tL=\h+\mathfrak n$. If $\tL$ is nilpotent, surjectivity of $\h\to\tL/[\tL,\tL]$ implies $\h=\tL$. Indeed, applying $\tL=\h+\gamma_2(\tL)$ successively to brackets gives $\tL=\h+\gamma_j(\tL)$ for every term of the lower central series. This is impossible by dimension. The formula for $\dim L$ follows from the dimension formula for a sum of subspaces.

The subspace $L\cap Z(\mathfrak n)$ is normalized by $\h$ since the latter normalizes $L$ and acts by derivations on $\mathfrak n$. It is centralized by $\mathfrak n$. By $\tL=\h+\mathfrak n$, it is an ideal of $\tL$ contained in $\h$. Effectiveness gives $L\cap Z(\mathfrak n)=0$. To test complementarity, it suffices to consider conjugations of the form $\exp(\operatorname{ad}v)$ with $v\in\mathfrak n$. Near the identity every group element can be written as $\exp v\,h$, where $h$ belongs to the local isotropy subgroup, since the differential of multiplication is surjective by $\tL=\h+\mathfrak n$. If complementarity holds somewhere in the connected group, analyticity implies that it holds somewhere in every neighborhood of the identity. For abelian $\mathfrak n$ this gives $L=0$ and $\dim\mathfrak n=3$.
\end{proof}
\noindent Thus the nilradical acts locally transitively, and the homogeneous space is locally of the form $N/L$ (we use the same letter for a subalgebra and the corresponding local subgroup). This allows us to exploit the structure of the nilpotent group without solving a general system of equations for six vector fields.

{\color{black}
\subsection{Exhaustion of the possible nilradicals}\label{niltypes21}
We derive the list directly in dimensions three through five, independently of the completeness of any tables of six-dimensional extensions. Write $\gamma_1=\mathfrak n$, $\gamma_{i+1}=[\mathfrak n,\gamma_i]$, $d=\dim\mathfrak n/\gamma_2$. Lifts of a basis of the abelianization generate $\mathfrak n$ by the argument in Theorem~\ref{nilfilter13}. For $\dim\mathfrak n>1$ we have $d\ge2$. The nonzero terms of the lower central series decrease strictly, and the bracket maps $\Lambda^2(\mathfrak n/\gamma_2)$ onto $\gamma_2/\gamma_3$.

If $\gamma_2=0$, the algebra is abelian. If $\dim\gamma_2=1$, the derived algebra is central, and the rank of the alternating form on the abelianization determines the type. Rank two gives $\mathfrak h_3$ with an abelian direct summand of the appropriate dimension. Rank four is possible here only in dimension five and gives $\mathfrak h_5$.

For $\dim\mathfrak n=4$ only $d=2$ remains. Take $z=[x,y]$, where $x,y$ generate the algebra. Then $\dim\gamma_3=1$. Choosing $y$ in the kernel of the map $v\mapsto[v,z]$ on the abelianization gives $[x,z]=w\ne0$, $[y,z]=0$. This is $A_{4,1}$.

Now let $\dim\mathfrak n=5$, $d=3$. If $\gamma_3=0$, the map from the exterior square of a three-dimensional space has a one-dimensional kernel. Every bivector in dimension three is decomposable. Thus, in a suitable basis, the only relation is $[U_1,U_2]=0$, and $[T,U_1],[T,U_2]$ are independent. This gives $A_{5,1}$.

If $\dim\gamma_3=1$, take $z=[x,y]$ and choose the third generator $c$ in the kernel of the form with values in $\gamma_2/\gamma_3$. Then $[x,c],[y,c]\in\gamma_3$ are central, and the Jacobi identity gives $[c,z]=0$. Changing $x,y$ and choosing $z$ anew gives $[x,z]=w\ne0$, $[y,z]=0$. Adding a multiple of $z$ to $c$ eliminates $[x,c]$. This leaves $[y,c]=\lambda w$. The zero value gives $A_{4,1}\oplus\R$, and a nonzero value gives $A_{5,5}$ after rescaling (one may take $x=e_5$, $y=e_4$, $z=-e_2$, $w=e_1$, $c=-e_3$ for $\lambda=1$).

Let $d=2$. Then $\dim\gamma_2=3$, $\dim\gamma_3=2$. If $\gamma_4=0$, the brackets of the two generators with their commutator are independent and central. This is $A_{5,3}$. Otherwise $\dim\gamma_4=1$, $\gamma_5=0$. Put $z=[x,y]$ and choose the generators so that $u=[z,y]$ generates $\gamma_3/\gamma_4$ and $[z,x]\in\gamma_4$. The Jacobi identity gives $[u,x]=0$, hence $w=[u,y]\ne0$. Apart from $[z,x]=\lambda w$, all remaining brackets vanish by the filtration. For $\lambda=0$ we obtain $A_{5,2}$. For $\lambda\ne0$, replacing $(x,z,u,w)$ by $(\lambda^{-1}x,\lambda^{-1}z,\lambda^{-1}u,\lambda^{-1}w)$ while keeping $y$ fixed reduces the coefficient to one and gives $A_{5,6}$. Thus there are exactly nine types in dimension five. They are distinguished by the dimensions of the terms of the lower central series and of the center, together with the dimension of the centralizer of the derived algebra for $A_{5,2},A_{5,6}$. See Section~\ref{unique-int11}.
}

\subsection{Three-dimensional nilradical}
\begin{theorem}\label{nil3-13}
Suppose that $\dim\mathfrak n=3$. Then there are precisely two classes of actions,
\[
 (x_1,x_2,x_3)'=(r_1x_1+b_1,r_2x_2+b_2,r_3x_3+b_3),
\]
\[
 (x,w)'=(rx+b,sw+c),\qquad x\in\R,\quad w\in\mathbb C,
\]
where the real scale factors are positive near the identity and $s\in\mathbb C^\times$. In both cases the isotropy subalgebra is abelian (type 3.1).
\end{theorem}
\begin{proof}
Complexify the adjoint representation of the solvable algebra and apply Lie's theorem. The common kernel of the diagonal characters is the nilradical. Indeed, this kernel is an ideal whose elements have nilpotent adjoint operators, so it is nilpotent by Engel's theorem. Conversely, all diagonal characters vanish on the nilradical. Since the adjoint action on $\tL/\mathfrak n$ is trivial, all nonzero characters occur on $\mathfrak n$. For the three-dimensional Heisenberg nilradical, the character on the center is the sum of the two characters on the quotient by the center, so their span has dimension at most two. This contradicts the fact that $\tL/\mathfrak n$ has dimension three. Hence $\mathfrak n$ is abelian. By Theorem~\ref{nilfilter13}, the subalgebra $\h$ is complementary to it and is abelian since $[\h,\h]\subset\mathfrak n\cap\h=0$. Its three diagonal characters on $\mathfrak n_{\mathbb C}$ are linearly independent. In particular, a generic element has three distinct eigenvalues, so the commuting operators are simultaneously diagonalizable. Complex conjugation either preserves all three eigenlines or interchanges two of them. This gives the algebras of multiplication operators on $\R^3$ and $\R\oplus\mathbb C$ and the stated affine actions. Their real weight structures distinguish them over $\R$. The orbit map is nonsingular at pairs whose difference is invertible in the corresponding algebra.
\end{proof}

\subsection{Four-dimensional filiform nilradical}
As shown above, a four-dimensional nilradical is isomorphic to $\R^4$, $A_{4,1}$, or $\mathfrak h_3\oplus\R$. Theorem~\ref{nilfilter13} excludes the first case. In $A_{4,1}$ choose a basis with nonzero brackets
\[
 [e_1,e_2]=e_3,\qquad [e_1,e_3]=e_4.
\]
This algebra is filiform. We derive the admissible six-dimensional extension directly and classify $L$ and the lifts of a complement in $\h$.
\begin{theorem}\label{filiform13}
Suppose that the nilradical is $A_{4,1}$. Then there are precisely three locally inequivalent actions. Their Lie algebras are isomorphic. In each case the isotropy subalgebra is of type 3.3, $p=0$.
\end{theorem}
\begin{proof}
On $\mathfrak n/[\mathfrak n,\mathfrak n]$ every derivation preserves the line spanned by the class of $e_2$ (characterized by $[e_2,[\mathfrak n,\mathfrak n]]=0$). Thus the diagonal characters on $\mathfrak n$ have the form $a,b,a+b,2a+b$. They span a two-dimensional character space since their common kernel is the nilradical, as in the proof of Theorem~\ref{nil3-13}. In particular, $a,b$ are linearly independent. Lifts of two quotient generators to $\h$ normalize $L=\h\cap\mathfrak n$, a one-dimensional noncentral subalgebra. The character of the action on $L$ is nonzero (all four weights are nonzero on a generic element). Since the bracket of the lifts lies in $L$, adding elements of $L$ to the lifts makes it zero. Their derivations commute, and a generic operator on $\mathfrak n$ has four distinct real eigenvalues. Hence in a weight basis we recover the stated brackets of $A_{4,1}$ and diagonal derivations $D_1,D_2$ with weights $(1,0,1,2)$ and $(0,1,1,1)$.

In this basis $L$ is one of the weight lines $\R e_i$. The central line $\R e_4$ is excluded. The other three lines are inequivalent under automorphisms of $\mathfrak n$ since $\R e_3$ lies in the derived algebra and the ranks of $\operatorname{ad}e_1,\operatorname{ad}e_2$ are two and one, respectively. The isotropy subalgebra has the form $\langle D_1,D_2,e_i\rangle$, so its derived algebra is one-dimensional and the isotropy subalgebra is isomorphic to $\mathfrak{aff}(\R)\oplus\R$.

To test complementarity in each case, we compute the determinant of the map $\exp(-\operatorname{ad}v)\h\to\tL/\h\simeq\mathfrak n/L$ induced by the natural projection, where $v=\sum_{i=1}^4v_i e_i$. Taking the columns in the order $D_1,D_2,e_i$ and the remaining coordinates in their natural order gives
\begin{align*}
 \Delta_1&=v_2(v_1^2v_2^2+24v_2v_4-12v_3^2)/12,\\
 \Delta_2&=-v_1^2(v_1^2v_2-12v_4)/12,\\
 \Delta_3&=-v_1^2v_2.
\end{align*}
None of these polynomials vanishes identically. For the central line the determinant vanishes by Theorem~\ref{nilfilter13}. This proves existence of all three actions and completeness of the list.
\end{proof}

The finite transformations are derived in Section~\ref{filiform-int11}.

\subsection{Four-dimensional nilradical \texorpdfstring{$\mathfrak h_3\oplus\R$}{h3 + R}}
Write $\mathfrak n=\langle U,V,Z,C\rangle$, $[U,V]=Z$. All noncentral lines are equivalent under automorphisms of $\mathfrak n$, so take $L=\R U$. Lifts to $\h$ of two basis vectors of the quotient $\tL/\mathfrak n$ span a two-dimensional parameter space $Q$. Denote the action of these lifts on $\mathfrak n$ by $D_q$. The condition $D_q L\subset L$, preservation of the center, and the identity $D_q[U,V]=[D_qU,V]+[U,D_qV]$ give the general form of the derivation
\begin{align}
 D_q U&=\alpha(q)U,\quad D_q V=b(q)U+\beta(q)V+c(q)Z+d(q)C,\nonumber\\
 D_q Z&=(\alpha(q)+\beta(q))Z,\quad D_q C=e(q)Z+\gamma(q)C,\label{heis4der13}
\end{align}
where all coefficients are linear forms on $Q$. The bracket of the lifts lies in $L$, and $[D_q,D_{q'}]$ is the corresponding multiple of $\operatorname{ad}U$.

\begin{theorem}\label{heis4-13}
Let the nilradical of the six-dimensional solvable Lie algebra of a locally sharply doubly transitive action be isomorphic to $\mathfrak h_3\oplus\R$. Then, up to local equivalence, the following two families occur, with the indicated exceptional subfamilies.
\begin{enumerate}
\item The forms $\beta,\gamma$ are independent. In the parameter coordinates $(\beta,\gamma)$ write $\alpha=A\beta+B\gamma$. We may assume $c=d=0$. The form $b$ vanishes unless $(A,B)=(1,0)$, and $e$ vanishes unless $(A,B)=(-1,1)$. In each exceptional case the corresponding form may be zero or an arbitrary nonzero linear form up to multiplication by a nonzero scalar.
\item We have $\beta=\gamma$, and $\beta,d$ are independent. We may assume $b=c=e=0$ and $\alpha=A\beta+d$, $A\in\R$.
\end{enumerate}
In both cases the parameters in $Q$ admit commuting lifts. The parameters in these normal forms are essential. The isotropy subalgebra is abelian if $\alpha=0$ and of type 3.3, $p=0$, otherwise. Cases 1 and 2 give \seriesid{R6} and \seriesid{R7}, respectively. The forms $b,e$ in Case 1 are denoted by $B_0,E_0$ in the table.
\end{theorem}
\begin{proof}
On $N/L$ use coordinates $(v,z,w)$ given by the representative $\exp(vV+zZ+wC)$. Up to the overall sign convention for fundamental vector fields, the fields corresponding to $U$ and the lift of $q$ are
\[
\begin{aligned}
&v\partial_z,\\
&\beta(q)v\partial_v+(d(q)v+\gamma(q)w)\partial_w\\
&\qquad+\big((\alpha(q)+\beta(q))z+c(q)v+e(q)w+b(q)v^2/2\big)\partial_z.
\end{aligned}
\]
Complementarity requires an open orbit of $\h$ on $N/L$. On the set $v\ne0$, such an orbit exists precisely when the polynomial
\[
 v^2\big((\beta_1d_2-\beta_2d_1)v+(\beta_1\gamma_2-\beta_2\gamma_1)w\big)
\]
does not vanish identically. Subscripts denote values of the forms on two basis elements of the parameter space. With rows ordered as $(v,w,z)$ and columns as $(U,q_1,q_2)$, this is the full determinant of the three fields. The first column is $(0,0,v)^{\mathsf T}$, and the first two entries of the other columns are $(\beta_i v,d_i v+\gamma_i w)^{\mathsf T}$. The derivations commute on the quotient $\mathfrak n/(L+\R Z)$, so $(\beta-\gamma)\wedge d=0$. If $\beta,\gamma$ are independent, adding a multiple of $C$ to $V$ eliminates $d$. If they are dependent, nonvanishing of the polynomial requires $\beta=\gamma$ and independence of $\beta,d$. This exhausts the possibilities.

Denote the chosen lift by $s(q)$. The identity $[D_q,D_{q'}]=\operatorname{ad}[s(q),s(q')]$ yields all conditions on the commutator. For linear forms set $(f\wedge g)(q,q')=f(q)g(q')-f(q')g(q)$. The coefficients along $U,C$ in the image of $V$ and along $Z$ in the image of $C$ are $(\alpha-\beta)\wedge b$, $(\gamma-\beta)\wedge d$, and $(\alpha+\beta-\gamma)\wedge e$, respectively. They vanish. The coefficient along $Z$ in the image of $V$ is $\alpha\wedge c+e\wedge d$ and determines the bracket of the lifts as a multiple of $U$. When the corresponding characters are distinct, adding a multiple of $U$ to $V$ and a multiple of $Z$ to $C$ eliminates $b,e$. The character identities $\alpha=\beta$ and $\alpha+\beta=\gamma$ cannot hold simultaneously since $\beta,\gamma$ are independent. In either case, even when weights coincide or vanish, adding elements of $L$ to the lifts eliminates $c$ (since $\operatorname{ad}U(V)=Z$). The derivations now commute. Since $\operatorname{ad}U$ is nonzero, the lifts themselves commute as well.

In the second case $\alpha,\beta$ are independent. Otherwise the diagonal characters in \eqref{heis4der13} would fail to span a two-dimensional space, so some element outside the nilradical would act nilpotently on it, contrary to the proof of Theorem~\ref{nil3-13}. Thus $\alpha-\beta$ and $\alpha+\beta-\gamma=\alpha$ are nonzero. The same changes eliminate $b,e$ (their commutation conditions are independent of $d$). We then eliminate $c$, and the lifts commute. Rescaling $C$ relative to $V$ normalizes the coefficient of $d$ in $\alpha$ to one.

To check completeness of the normal forms, note that an automorphism of $\mathfrak n$ preserving $L$ has the form
\[
 U\mapsto uU,\quad V\mapsto v_0 V+s_0 U+c_0 Z+d_0 C,\quad
 Z\mapsto uv_0 Z,\quad C\mapsto w_0 C+e_0 Z,
\]
where $uv_0w_0\ne0$. Thus $\alpha,\beta,\gamma$ are the characters on the one-dimensional subquotients $L$, $\mathfrak n/(L+Z(\mathfrak n))$, $Z(\mathfrak n)/[\mathfrak n,\mathfrak n]$, respectively. In the first case the normalized parameters $(A,B)$ are invariant. In an exceptional case $b$ or $e$ changes only by a nonzero scalar factor, and adding multiples of $U$ to the lifts affects only $c$. In the second case $d$ is determined up to scaling, so the coefficient $A$ in $\alpha=A\beta+\lambda d$ is invariant. The two cases are distinguished by whether the characters $\beta,\gamma$ coincide. This proves completeness and uniqueness in the classification of effective pairs. Conversely, each normalized family gives two commuting derivations. In the first case $\beta,\gamma$ are independent, and in the second $\alpha,\beta$ are independent. Thus no element outside $\mathfrak n$ has nilpotent adjoint operator. Indeed, in the basis used in \eqref{heis4der13}, adding an inner derivation from $\mathfrak n$ does not change the diagonal characters. Hence $\mathfrak n$ is the nilradical of each extension constructed above. The determinant of the three isotropy fields is a nonzero polynomial since the coefficient of $v^2w$ in the first case and of $v^3$ in the second is nonzero. This gives complementarity and hence effectiveness. The brackets $[q,U]=\alpha(q)U$ yield the stated isotropy type.
\end{proof}

In coordinates $(v,z,w)$ the first family is given by
\begin{align}
 v'&=rv+p,\quad w'=sw+q,\nonumber\\
 z'&=r^{A+1}s^B z+\tfrac12 r^2 b(\ln r,\ln s)v^2
       +s e(\ln r,\ln s)w+tv+h_0,\label{heis4finite13a}
\end{align}
where $r,s>0$ and $b,e$ satisfy the parameter restrictions of the theorem. For the second family we obtain
\begin{equation}\label{heis4finite13b}
 v'=rv+p,\qquad w'=r(w+\eta v)+q,\qquad
 z'=r^{A+1}e^\eta z+tv+h_0.
\end{equation}
These formulas follow by exponentiating \eqref{heis4der13} and applying left translations of the nilpotent group. For $\Delta v\ne0,\Delta w\ne0$ in the first family and $\Delta v\ne0$ in the second, the images of two points determine the scale factors (and $\eta$ in the second case) and then $p,q,t,h_0$ uniquely. This verifies local sharp double transitivity directly.

\subsection{Five-dimensional nilradicals. Preliminary exclusions}\label{nil5-13}
Of the nine types of five-dimensional nilradicals, we first exclude $\R^5$, $\mathfrak h_3\oplus\R^2$, and the five-dimensional Heisenberg algebra $A_{5,4}$. Theorem~\ref{nilfilter13} excludes the first type. For the other two we prove the following lemma.
\begin{lemma}\label{2stepfilter13}
Suppose that $\dim\mathfrak n=5$, $[\mathfrak n,\mathfrak n]\subset Z(\mathfrak n)$, and $\dim[\mathfrak n,\mathfrak n]\le1$. Then no locally sharply doubly transitive action has this nilradical.
\end{lemma}
\begin{proof}
By Theorem~\ref{nilfilter13}, the nilradical acts locally transitively and $\dim L=2$. If a regular pair existed, its second isotropy subalgebra could be chosen in the form $e^{\operatorname{ad}v}\h$ with $v\in\mathfrak n$. Since $[\mathfrak n,\mathfrak n]\subset Z(\mathfrak n)$, we have $e^{\operatorname{ad}v}u-u=[v,u]$ for $u\in L$. Thus the projection of $e^{\operatorname{ad}v}L$ to $\mathfrak n/L$ has rank at most one, contradicting complementarity of the isotropy subalgebras.
\end{proof}

\begin{theorem}\label{A51-13}
Let $\tL$ be a six-dimensional solvable real Lie algebra with a three-dimensional subalgebra $\h$ satisfying \eqref{pairdet01}. Suppose that the nilradical is of type $A_{5,1}$, that is,
\[
 \mathfrak n=\R T\oplus\langle U_1,U_2,Z_1,Z_2\rangle,
 \qquad [T,U_i]=Z_i\quad(i=1,2).
\]
Then the corresponding actions are classified by pairs $(A,b)$, where $A$ is an arbitrary real two-by-two matrix up to similarity and $b$ is an element of $\R^2/(A-I)\R^2$. If $1$ is not an eigenvalue of $A$, take $b=0$. Otherwise there are precisely two possibilities, $b=0$ and $b\ne0$, up to the stated equivalence. The isotropy subalgebra is given by $[H,U]=AU$ and $[U_1,U_2]=0$. A representative of the class $b$ is denoted by $b_0$ in \seriesid{R8}.
\end{theorem}
\begin{proof}
By Theorem~\ref{nilfilter13}, $L$ is a two-dimensional abelian subalgebra meeting the center trivially. Its image in the quotient $\mathfrak n/Z(\mathfrak n)$ is a plane. By commutativity this plane coincides with $\langle U_1,U_2\rangle$ modulo the center. Indeed, if one vector has a nonzero $T$-component, vanishing of the bracket forces every vector in the plane to be proportional to it. Adding central terms to $U_i$ reduces $L$ to $\langle U_1,U_2\rangle$.

Choose $H\in\h$ outside $\mathfrak n$. The derivation $D=\operatorname{ad}H$ preserves $L$ and hence has the form
\[
 D T=aT+b+c,\quad D|_L=A,\quad D|_{Z(\mathfrak n)}=aI+A,
\]
where $b\in L$, $c\in Z(\mathfrak n)$, and the last identity follows from $[T,U_i]=Z_i$. Adding an element of $L$ to $H$ eliminates $c$. On $N/L$ the fields of $L$ act along the two central coordinates and have rank two whenever the $T$-coordinate satisfies $x\ne0$. With the convention of Section~\ref{A51-int11}, the field representing $H$ has $x$-component $-ax$. Hence complementarity is equivalent to $a\ne0$. Normalize $a=1$. Adding an element of $L$ to $T$ changes $b$ by an element of $(A-I)L$. An automorphism preserving $L$ acts on it by a matrix $P\in GL(2,\R)$, on $T$ modulo $L+Z(\mathfrak n)$ by a nonzero scalar, and on the center by the corresponding product of these actions. Thus $A$ is determined up to similarity, while the class of $b$ is further subject to the action of the centralizer of $A$ and multiplication by a nonzero scalar. In the presence of the eigenvalue $1$, the cokernel of $A-I$ is one-dimensional unless $A=I$, in which case the centralizer is the whole group $GL(2,\R)$. In either case all nonzero classes are equivalent. This completes the normalization.
\end{proof}
The finite transformation formula for \seriesid{R8} is derived in Section~\ref{A51-int11}.

\subsection{Five-dimensional nilradicals. Further classification}\label{nil5-14}
Consider the remaining five-dimensional nilradicals from Section~\ref{niltypes21}. For each pair we choose $H\in\h\setminus\mathfrak n$ and derive conditions on the plane $L$ and on the derivation defined by $H$. This choice applies equally to decomposable and indecomposable extensions since $\tL=\mathfrak n\dotplus\R H$.

\subsubsection{A criterion on the abelianization of the nilradical}
\begin{lemma}\label{nilabel14}
Let $\tL=\mathfrak n\rtimes\R D$, $\dim\mathfrak n=5$, and $\h=L\dotplus\R H$, where $L=\h\cap\mathfrak n$, $H\equiv D\pmod{\mathfrak n}$. If $\h$ and a conjugate isotropy subalgebra are complementary, then
\[
\begin{gathered}
 \dim L=2,\quad [L,L]=0,\quad [L,H]\subset L,\\
 L\cap Z(\mathfrak n)=0,\quad \dim\bigl(L+[\mathfrak n,\mathfrak n]\bigr)=4.
\end{gathered}
\]
\end{lemma}
\begin{proof}
The first conditions follow from Theorem~\ref{nilfilter13} and the fact that every two-dimensional nilpotent algebra is abelian. By the same theorem, the nilradical acts locally transitively, and it suffices to consider small conjugations $\operatorname{Ad}(\exp v)$, $v\in\mathfrak n$. In the abelianization of $\mathfrak n$ the images of $L$ and $\operatorname{Ad}(\exp v)L$ coincide. Thus, of the five vectors obtained by taking bases of $L$ and $\operatorname{Ad}(\exp v)L$ together with $\operatorname{Ad}(\exp v)H-H$, only the last can have a nonzero projection to $\mathfrak n/(L+[\mathfrak n,\mathfrak n])$. This quotient has dimension at most one. If it had dimension zero, then $\mathfrak n=L+\gamma_2(\mathfrak n)$, where $\gamma_j$ denotes the lower central series. Since $L$ is closed under the bracket and $\gamma_{j+1}=[\mathfrak n,\gamma_j]$, induction gives $\mathfrak n=L+\gamma_j(\mathfrak n)$ for every $j$. Indeed, $\mathfrak n=L+\gamma_j$ implies $[\mathfrak n,\mathfrak n]\subset L+\gamma_{j+1}$. Nilpotence gives $\mathfrak n=L$, a contradiction. Thus the quotient is one-dimensional.
\end{proof}

\begin{lemma}\label{rank-reduction09}
Let $\tL$ be a six-dimensional Lie algebra, $\h$ a three-dimensional subalgebra, and $\mathfrak n$ a nilpotent ideal such that $\tL=\h+\mathfrak n$. Put $L=\h\cap\mathfrak n$ and let $\pi_L:\mathfrak n\to\mathfrak n/L$ denote the natural projection. Then for every $v\in\mathfrak n$,
\begin{equation}\label{det14}
\tL=\h\dotplus e^{\operatorname{ad}v}\h\quad\Longleftrightarrow\quad
\det Q_v\ne0,\qquad Q_v=\pi_L(e^{\operatorname{ad}v}-I)|_{\h}.
\end{equation}
If $\dim\mathfrak n=5$ and $\dim(L+J)=4$, where $J=[\mathfrak n,\mathfrak n]$, write $\h=L+\R H$, $D=\operatorname{ad}H|_{\mathfrak n}$. In compatible bases,
\begin{equation}\label{factor09}
 \det Q_v=\ell(v)\det C_v,\qquad
 C_v(u)=(e^{\operatorname{ad}v}-I)u\bmod(L\cap J),\quad u\in L,
\end{equation}
where $C_v:L\to J/(L\cap J)$ and $\ell(v)$ is the coordinate of $-Dv$ in the one-dimensional quotient $\mathfrak n/(L+J)$.
\end{lemma}
\begin{proof}
Since $[\mathfrak n,\tL]\subset\mathfrak n$, the map $e^{\operatorname{ad}v}-I$ sends $\h$ into $\mathfrak n$. Now $\tL/\h\simeq\mathfrak n/L$ gives \eqref{det14}. In particular, a nonzero determinant ensures effectiveness since an ideal of $\tL$ contained in $\h$ would also lie in its conjugate. If $\dim\mathfrak n=5$, then $(e^{\operatorname{ad}v}-I)L\subset J$. Choose a basis of $\h$ consisting of two basis vectors of $L$ and $H$, and a basis of $\mathfrak n/L$ consisting of two basis vectors of $(L+J)/L$ and a complementary vector. The matrix of $Q_v$ is then block triangular. Modulo $L+J$ only $[v,H]=-Dv$ remains, since all higher brackets lie in $J$. This proves \eqref{factor09}. Both factors are polynomials in $v$ by nilpotence of $\operatorname{ad}v$. Since $\mathfrak n$ acts locally transitively on the coset space, a regular pair exists precisely when neither polynomial in \eqref{factor09} vanishes identically.
\end{proof}

The table lists the planes $L$ for all admissible five-dimensional nilradicals. We justify the normalizations below. We normalize $D$ so that its weight on $\mathfrak n/(L+J)$ is $1$ or $-1$, depending on the sign convention for the bracket. Then $|\ell(tX)|=|t|$. The sign of $\det C_{tX}$ depends on the basis order. All entries in that column are nonzero for $t\ne0$.
\begin{center}\small
\begin{tabular}{l|l|l|l}
$\mathfrak n$ & $L$ & $X$ & $\det C_{tX}$ (up to sign)\\\hline
$A_{5,1}$ & $\langle U_1,U_2\rangle$ & $T$ & $t^2$\\
$A_{5,2}$ & $\langle e_3,e_4\rangle$ & $e_5$ & $t^4/12$\\
$A_{5,2}$ & $\langle e_2,e_4\rangle$ & $e_5$ & $t^2$\\
$A_{4,1}\oplus\R$ & $\langle e_2,e_3+e_5\rangle$ & $e_1$ & $t^2$\\
$A_{5,5}$ & $\langle e_3,e_5\rangle$ & $e_4$ & $t^2$\\
$A_{5,6}$ & $\langle e_2,e_4\rangle$ & $e_5$ & $t^2$
\end{tabular}
\end{center}
To compute the entries, apply the finite sum $\sum_{j\ge1}(t\operatorname{ad}X)^j/j!$ to the two basis elements of $L$ and take coordinates in $J/(L\cap J)$. For example, in $A_{5,2}$ with $L=\langle e_3,e_4\rangle$ and quotient basis $(e_1,e_2)$, the columns are $(t^2/2,-t)^{\mathsf T}$ and $(-t^3/6,t^2/2)^{\mathsf T}$, giving determinant $t^4/12$. In all other rows the first-order brackets already give the required coefficients, up to possible higher-order terms that leave the determinant unchanged.

\subsubsection{Exclusion of type \texorpdfstring{$A_{5,3}$}{A(5,3)}}
\begin{theorem}\label{A53-14}
Suppose that a six-dimensional solvable Lie algebra has five-dimensional nilradical of type $A_{5,3}$. Then it admits no effective locally sharply doubly transitive action on a three-dimensional manifold.
\end{theorem}
\begin{proof}
In $A_{5,3}$ the nonzero brackets are
\[
 [e_4,e_5]=e_2,\qquad [e_2,e_4]=e_3,\qquad [e_2,e_5]=e_1.
\]
Here $J=\langle e_1,e_2,e_3\rangle$, $Z(\mathfrak n)=\langle e_1,e_3\rangle$. Lemma~\ref{nilabel14} gives $\dim(L\cap J)=1$. Thus $L$ has a basis $u=ae_4+be_5+u_0$, $v=ce_2+v_0$, where $(a,b)\ne(0,0)$, $u_0\in J$, $v_0\in Z(\mathfrak n)$, and $c\ne0$ (since $L\cap Z(\mathfrak n)=0$). But $[u,v]=-c(ae_3+be_1)\ne0$, contradicting commutativity of $L$.
\end{proof}

\subsubsection{Complete classification for \texorpdfstring{$A_{5,6}$}{A(5,6)}}
\begin{theorem}\label{A56-14}
Consider six-dimensional solvable Lie algebras with five-dimensional nilradical of type $A_{5,6}$. Then, up to local equivalence, there is precisely one effective locally sharply doubly transitive action among all these algebras. In the basis of the nilradical chosen below we may take $[e_i,D]=(6-i)e_i$, $1\le i\le5$, $\h=\langle e_2,e_4,D\rangle$.
\end{theorem}
\begin{proof}

Define $A_{5,6}$ by the following brackets,
\[
 [e_3,e_4]=e_1,\quad [e_2,e_5]=e_1,\quad [e_3,e_5]=e_2,\quad [e_4,e_5]=e_3.
\]
Choose $H\in\h\setminus\mathfrak n$ and let $B$ denote the derivation $B(u)=[u,H]$. The lower central series has terms $\gamma_2=\langle e_1,e_2,e_3\rangle$, $\gamma_3=\langle e_1,e_2\rangle$, $\gamma_4=\R e_1$. The centralizer of $\gamma_3$ in $\mathfrak n$ is $\langle e_1,e_2,e_3,e_4\rangle$, so the line spanned by the class of $e_4$ in the abelianization is characteristic. Denote the weights on this line and on the one-dimensional quotient by $a,b$, respectively. Then $Be_4\equiv ae_4\pmod{\gamma_2}$ and $Be_5\equiv be_5+ce_4\pmod{\gamma_2}$.

The brackets $[e_4,e_5]$, $[e_3,e_5]$, $[e_2,e_5]$ give successive weights $a+b,a+2b,a+3b$ on $\gamma_2/\gamma_3,\gamma_3/\gamma_4,\gamma_4$. The bracket $[e_3,e_4]=e_1$ also gives weight $2a+b$ on $\gamma_4$. Hence $a=2b$. If $b=0$, all weights vanish. Then $\operatorname{ad}H$ is nilpotent, and by Lie's and Engel's theorems the entire solvable algebra $\tL$ is nilpotent (see the proof of Theorem~\ref{nil3-13}), a contradiction. Normalize $b=1$. The operator $B$ has five distinct eigenvalues $5,4,3,2,1$.

Choose eigenvectors of weights $2$ and $1$ as $e_4',e_5'$, then define $e_3'=[e_4',e_5']$, $e_2'=[e_3',e_5']$, $e_1'=[e_2',e_5']$. These vectors are nonzero since their images in the corresponding lower central series quotients are nonzero. If $e_4'\equiv \alpha e_4$ and $e_5'\equiv \beta e_5+\sigma e_4$ modulo $\gamma_2$, then $[e_3',e_4']=(\alpha/\beta^2)e_1'$, where $\alpha\beta\ne0$. Rescaling $e_4'$ and the vectors defined in terms of it reduces this coefficient to one. The remaining brackets either follow from the definitions or vanish by weight considerations. We obtain $[e_i^\prime,H]=(6-i)e_i^\prime$.

Since $L$ is invariant under $B$, it is spanned by two eigenvectors. Excluding the central line leaves only the abelian planes $\langle e_2',e_3'\rangle$ and $\langle e_2',e_4'\rangle$. The first lies in $\gamma_2$, contrary to Lemma~\ref{nilabel14}. For the second, Lemma~\ref{rank-reduction09} gives a nonzero determinant at $v=te_5'$, $t\ne0$. Thus it gives an admissible pair. All the original pairs reduce to this single representative.
\end{proof}

The finite transformations of \seriesid{R19} and the corresponding basis of fields are given in Section~\ref{A56-int11}.

\subsubsection{Admissible pairs for \texorpdfstring{$A_{5,2}$}{A(5,2)}}
The nilradical $A_{5,2}$ is defined by the brackets
\[
 [e_2,e_5]=e_1,\quad [e_3,e_5]=e_2,\quad [e_4,e_5]=e_3.
\]
Put $W=\langle e_1,e_2,e_3,e_4\rangle$. This is a characteristic abelian ideal of the nilradical. Indeed, every abelian subalgebra not contained in $W$ has dimension at most two, since the centralizer of an element $u\notin W$ in $W$ is $\R e_1$. Moreover, a two-dimensional abelian subalgebra $L\not\subset W$ must contain the central line $\R e_1$. Hence $L\subset W$ for every admissible pair.

\begin{theorem}\label{A52-14}
Let $\tL$ be a six-dimensional solvable real Lie algebra with nilradical $A_{5,2}$, and let $\h$ be a three-dimensional subalgebra. Then \eqref{pairdet01} holds for some element of the connected Lie group integrating the algebra if and only if the pair $(\tL,\h)$ is isomorphic to one of the following pairs. Let $\mathfrak d(b)$ denote the extension defined by $[e_i,D]=(b+4-i)e_i$ for $1\le i\le4$ and by $[e_5,D]=e_5$. For the extension $\mathfrak d_*$ take $b=1$ and replace the last bracket by $[e_5,D]=e_5+e_4$. The list is
\begin{align*}
 {\mathfrak d(b)}:\quad &\langle e_3,e_4,D+\varepsilon e_2\rangle,\\
 &\varepsilon=0\text{ if }b\ne-2,\quad \varepsilon\in\{0,1\}\text{ if }b=-2;\\
 &\langle e_2,e_4,D+\varepsilon e_3\rangle,\\
 &\varepsilon=0\text{ if }b\ne-1,\quad \varepsilon\in\{0,1\}\text{ if }b=-1;\\
 {\mathfrak d_*}:\quad &\langle e_3,e_4,D\rangle,\qquad \langle e_2,e_4,D\rangle.
\end{align*}
Here $b\in\R$. Distinct parameter values, different planes, and different admissible values of $\varepsilon$ give locally inequivalent actions.
\end{theorem}
Effectiveness alone does not suffice here. For example, in ${\mathfrak d(0)}$ with weights $3,2,1,0,1$ for $[\,\cdot\,,D]$, the subalgebra $\h_*=\langle e_2,e_3,D\rangle$ is effective. Indeed, taking the bracket with $e_5$ excludes elements with a nonzero component along $D$ from any ideal contained in $\h_*$, and repeated brackets with $e_5$ take any nonzero vector in the plane $\langle e_2,e_3\rangle$ to a nonzero multiple of $e_1$ after a suitable number of steps. Yet in the three-dimensional quotient by $[\mathfrak n,\mathfrak n]$, the images of $\h_*$ and of any of its conjugates are one-dimensional. Their sum cannot span the quotient.
\begin{proof}

Choose $H\in\h\setminus\mathfrak n$ and work directly with the derivation $B(u)=[u,H]$. Put $Jw=[w,e_5]$ for $w\in W$. Since $W$ is characteristic, we have $B(W)\subset W$, $B(e_5)=a e_5+u$, $u\in W$. The derivation identity and commutativity of $W$ give
\begin{equation}\label{A52-der04}
 (B|_W)J-J(B|_W)=aJ.
\end{equation}
If $a=0$, the quotient $\tL/W$ is abelian and the image of $\h$ is one-dimensional ($L\subset W$). Thus conjugate isotropy subalgebras cannot be complementary. Normalize $a=1$. The operator $J$ has a single Jordan block, and the kernels of its powers are invariant under $B$. If the weight of $B$ on $W/JW$ is $b$, then \eqref{A52-der04} gives four distinct real weights $b+3,b+2,b+1,b$. Choosing an eigenvector $e_4$ of weight $b$ outside $JW$ and setting $e_3=Je_4$, $e_2=J^2e_4$, $e_1=J^3e_4$ gives the original nilradical brackets and a diagonal operator $B|_W$. In this basis $L$ is a coordinate plane. The condition $L\cap Z(\mathfrak n)=0$ excludes $e_1$, and Lemma~\ref{nilabel14} excludes $\langle e_2,e_3\rangle$. Thus only $L_{34}=\langle e_3,e_4\rangle$ and $L_{24}=\langle e_2,e_4\rangle$ remain.

Replacing $e_5$ by $e_5+v$, $v\in W$, changes $u$ to $u+(B|_W-I)v$ and preserves $J$. Replacing $H$ by $H+l$, $l\in L$, preserves $\h$ and changes $u$ to $u-Jl$. Thus the residual coefficients are determined by the quotient
\begin{equation}\label{A52-quot04}
 \frac{W}{(B|_W-I)W+J(L)}.
\end{equation}
Computing with the four weights gives the following table. In all other cases the quotient vanishes.
\begin{center}\small
\begin{tabular}{c|c|c}
$L$ & value of $b$ & basis of the quotient \eqref{A52-quot04}\\\hline
$L_{34}$ & $-2$ & $e_1$\\
$L_{24}$ & $-1$ & $e_2$\\
$L_{34},L_{24}$ & $1$ & $e_4$
\end{tabular}
\end{center}
Scaling all of $W$ by the same nonzero factor normalizes any nonzero residual class. For $b=-2$ and $L=L_{34}$ take $u=-\varepsilon e_1$. Then setting $D=H-\varepsilon e_2$ gives $[e_5,D]=e_5$ and $\h=L+\R(D+\varepsilon e_2)$. For $b=-1$ and $L=L_{24}$ we similarly obtain $u=-\varepsilon e_2$, $D=H-\varepsilon e_3$. For $b=1$ and a nonzero residual class put $u=e_4$, $D=H$. For the zero class take $D=H$. This gives both extensions $\mathfrak d(b)$ and $\mathfrak d_*$.

By Lemma~\ref{rank-reduction09}, all choices of the residual class give nonzero determinants at $v=te_5$, $t\ne0$. Thus all the listed pairs are admissible.

The two planes are inequivalent since $\dim(L\cap\gamma_3(\mathfrak n))$ differs, where $\gamma_3=\langle e_1,e_2\rangle$. Normalizing the weight on $\mathfrak n/W$ fixes the scale of $H$, and the weight on $W/JW$ is $b$ and hence invariant. To distinguish zero from nonzero residual classes at all three exceptional values, we use a single test. Is there a normalized lift $H+l$ in $\h$, $l\in L$, such that the operator $[\cdot,H+l]$ has an eigenvector of weight $1$ outside $W$? After rescaling, the vector has the form $e_5+v$, $v\in W$. Its equation is $u+(B|_W-I)v-Jl=0$. Thus the condition is equivalent to vanishing of the class in \eqref{A52-quot04}. Every isomorphism of pairs preserves this condition since $W$ is characteristic and the weight on $\mathfrak n/W$ fixes the scale of the lift. This distinguishes the two residual classes in all three cases.
\end{proof}

The finite transformations of \seriesid{R9}--\seriesid{R12} are derived in Section~\ref{A52-int11}.

\subsection{The nilradicals \texorpdfstring{\mbox{$A_{4,1}\oplus\R$} and $A_{5,5}$}{A(4,1) + R and A(5,5)}}\label{nil5-15}
For these two types we determine the planes $L$ and the general derivation matrices in Section~\ref{derivation-matrices11} (Theorems~\ref{A41-15} and~\ref{A55-15}). Up to automorphisms of the nilradical, the only admissible planes are $L=\langle e_2,e_3+e_5\rangle$ and $L=\langle e_3,e_5\rangle$, respectively. In both cases Lemma~\ref{rank-reduction09} reduces complementarity to nonvanishing of the weight on the one-dimensional quotient $\mathfrak n/(L+[\mathfrak n,\mathfrak n])$. We normalize the resulting matrices below.

\paragraph{Local realization.} Let $N$ be the simply connected nilpotent group with Lie algebra $\mathfrak n$, and put $H_L=\exp L$. The space $N/H_L$ carries an action of the semidirect product $N\rtimes_{\exp(s\mathcal D)}\R$ in which $(n,s)$ sends $uH_L$ to $n\exp(s\mathcal D)(u)H_L$ (the exponential of the derivation also denotes the corresponding automorphism of $N$). This gives an explicit local realization of all the pairs under consideration via the finite Baker--Campbell--Hausdorff series. To remove repetitions, we must identify parameters related by automorphisms of the pair $(\mathfrak n,L)$, rescaling of $D$, and replacement of $D$ by $D+u$, $u\in L$.

\subsection{General derivation matrices}\label{derivation-matrices11}
For the two remaining types of nilradicals we find the derivations preserving $L$. Write $[D,u]=\mathcal D u$. We normalize the derivations in Section~\ref{norm16}.
\begin{theorem}\label{A41-15}
Let $\tL$ be a six-dimensional solvable real Lie algebra with nilradical $\mathfrak n=A_{4,1}\oplus\R$. The nonzero brackets in the nilradical are $[e_1,e_2]=e_3$, $[e_1,e_3]=e_4$. Then every admissible pair can be reduced to the form
\[
\begin{gathered} L=\langle e_2,e_3+e_5\rangle,\qquad \h=L+\R D,\\
 \mathcal D=\begin{pmatrix}
 a&0&0&0&0\\ b&g&0&0&0\\ c&h&a+g&0&0\\ d&0&h&2a+g&-h\\ e&h&0&0&a+g
 \end{pmatrix},\quad a\ne0.\end{gathered}
\]
Conversely, every such pair is admissible.
\end{theorem}
\begin{proof}
The plane $L$ is abelian and meets the center trivially. Its projection to the quotient by the center is two-dimensional. If one basis vector has a nonzero component along $e_1$, commutativity forces the projections of the two vectors to $\langle e_1,e_2,e_3\rangle$ to be proportional, which is impossible. Thus
$L=\langle e_2+\alpha e_4+\beta e_5,e_3+\gamma e_4+\delta e_5\rangle$.
Denote the two displayed vectors by $u,v$. The dimension of $L+[\mathfrak n,\mathfrak n]$ is four exactly when $\delta\ne0$. In this case put
\[
 e_1'=e_1,\quad e_2'=u+\gamma v,\quad
 e_3'=e_3+\gamma e_4,\quad e_4'=e_4,\quad e_5'=\delta e_5.
\]
The determinant of the change of basis is $\delta$. We have $[e_1',e_2']=e_3'$, $[e_1',e_3']=e_4'$, and all other brackets vanish. Since $v=e_3'+e_5'$ and $u=e_2'-\gamma v$, we obtain $L=\langle e_2',e_3'+e_5'\rangle$.

Preservation of $L$ and of the center together with the identities $e_3=[e_1,e_2]$, $e_4=[e_1,e_3]$ yields the stated matrix. Indeed, $\mathcal D e_2=g e_2+h(e_3+e_5)$, $\mathcal D e_3=(a+g)e_3+h e_4$, $\mathcal D e_4=(2a+g)e_4$, $\mathcal D e_5=(a+g)e_5-h e_4$. The other brackets impose no restrictions. When $a=0$, the space $L+[\mathfrak n,\mathfrak n]$ contains all differences $\exp(\operatorname{ad}v)D-D$ and both planes $L,\exp(\operatorname{ad}v)L$, so complementarity is impossible. When $a\ne0$, Lemma~\ref{rank-reduction09} gives a nonzero determinant for $v=te_1$, $t\ne0$. This also ensures effectiveness of the local homogeneous model. The nonzero weight on the quotient by $L+[\mathfrak n,\mathfrak n]$ guarantees that $\mathfrak n$ is the nilradical of the extension.
\end{proof}

\begin{theorem}\label{A55-15}
Let $\tL$ be a six-dimensional solvable real Lie algebra with nilradical $\mathfrak n=A_{5,5}$. The nonzero brackets in the nilradical are $[e_3,e_4]=e_1$, $[e_2,e_5]=e_1$, $[e_4,e_5]=e_2$. Then all admissible pairs have representatives of the form
\[
\begin{gathered} L=\langle e_3,e_5\rangle,\qquad \h=L+\R D,\\
 \mathcal D=\begin{pmatrix}
 a+2b&k-f&0&m&0\\
 0&a+b&0&k&0\\
 0&0&2b&h&f\\
 0&0&0&a&0\\
 0&0&0&0&b
 \end{pmatrix},\quad a\ne0.\end{gathered}
\]
Conversely, all these parameter values are admissible.
\end{theorem}
\begin{proof}
The derived algebra is $\langle e_1,e_2\rangle$. By Lemma~\ref{nilabel14}, the projection of $L$ to the abelianization is two-dimensional. Vanishing of the $e_2$-component of the bracket means that the projections to $\langle e_4,e_5\rangle$ are linearly dependent. Thus we can choose a basis of $L$ of the form $u=e_3+\alpha e_2+\beta e_1$, $v=s e_4+t e_5+\gamma e_2+\delta e_1$, where $(s,t)\ne(0,0)$. The condition $[u,v]=0$ means $s+\alpha t=0$, hence $t\ne0$. After rescaling $v$ we have $t=1$. The change of basis $e_3'=u$, $e_5'=v$, $e_4'=e_4$, $e_2'=e_2$, $e_1'=e_1$ preserves every bracket and is therefore an automorphism. This gives the stated plane.

Preservation of $L$ implies $\mathcal D e_3=C e_3+E e_5$, $\mathcal D e_5=f e_3+b e_5$. Write $\mathcal D e_4=m e_1+k e_2+h e_3+a e_4+j e_5$. Applying the derivation to $[e_3,e_4]=e_1$ and using centrality of $\mathcal D e_1$ gives $E=0$. Applying it to $[e_4,e_5]=e_2$ and $[e_2,e_5]=e_1$ gives $C=2b$, $\mathcal D e_2=(a+b)e_2+(k-f)e_1$. From $[e_2,e_4]=0$ we obtain $j=0$. The remaining identities follow directly. As above, considering the quotient by $L+[\mathfrak n,\mathfrak n]$ shows that $a\ne0$ is necessary. For $v=te_4$, $t\ne0$, Lemma~\ref{rank-reduction09} gives a nonzero determinant. Thus the condition is sufficient, and the nilradical indeed has dimension five.
\end{proof}

\paragraph{Isotropy types.} In Theorem~\ref{A41-15}, the restriction $\mathcal D|_L$ has distinct eigenvalues $g,a+g$. The isotropy subalgebra is of type 3.3. In Theorem~\ref{A55-15}, when $b\ne0$ the eigenvalues $2b,b$ are distinct, giving type 3.3 with $p=1/2$. For $b=f=0$ the isotropy subalgebra is abelian, and for $b=0$, $f\ne0$ it is the Heisenberg algebra since $[D,e_5]=f e_3$ is its only nonzero basis bracket. The last case does not belong to the diagonal family \seriesid{R16}.

\subsection{Normalization of derivations for \texorpdfstring{\mbox{$A_{4,1}\oplus\R$} and $A_{5,5}$}{A(4,1) + R and A(5,5)}}\label{norm16}
We normalize the parameters of Theorems~\ref{A41-15} and~\ref{A55-15}.
\begin{lemma}
Let $\mathfrak t=\mathfrak n\rtimes\R D$, $\h=L+\R D$, where $\mathfrak n$ is the five-dimensional nilradical. Then two pairs with fixed $\mathfrak n,L$ are isomorphic if and only if their derivations are related by
\[
 \mathcal D' = \lambda\psi\mathcal D\psi^{-1}+\operatorname{ad}u,
 \quad \lambda\ne0,\quad \psi\in\Aut(\mathfrak n),\quad \psi(L)=L,\quad u\in L.
\]
\end{lemma}
\begin{proof}
An isomorphism preserves the characteristic nilradical and its intersection with the isotropy subalgebra, and sends a complementary generator to a nonzero multiple of a complementary generator plus an element of $L$. Conversely, these transformations define isomorphisms of pairs.
\end{proof}
\begin{theorem}\label{norm41-16}
Let the nilradical be $A_{4,1}\oplus\R$ and choose the basis $x=e_1,u=e_2,v=e_3+e_5,z=e_3,w=e_4$ with $L=\langle u,v\rangle$. Then the pairs of Theorem~\ref{A41-15} have the following pairwise inequivalent representatives
\[
\begin{aligned}
\mathcal D x&=x+\varepsilon u+\delta v,&\mathcal D u&=g u,\\
\mathcal D v&=(1+g)v,&\mathcal D z&=(1+g)z,&\mathcal D w&=(2+g)w.
\end{aligned}
\]
Here $(\varepsilon,\delta)=(0,0)$ for arbitrary $g\in\R$. The additional possibilities are $(g,\varepsilon,\delta)=(1,1,0),(0,0,1)$.
\end{theorem}
\begin{proof}
In this basis the nonzero brackets are $[x,u]=z$, $[x,z]=[x,v]=w$. Rescale $D$ so that $a=1$. In the original matrix $\mathcal D u=g u+h v$, $\mathcal D v=(1+g)v$. The change $u'=u-hv$, $z'=z-hw$ (with all other vectors fixed) preserves all brackets and $L$, diagonalizes the restriction to $L$, and eliminates the off-diagonal term in the image of $z'$. Next, adding to $D$ a suitable linear combination of $u',v$ eliminates the components of $\mathcal D x$ along $z',w$ since $[u',x]=-z'$, $[v,x]=-w$. This leaves $\mathcal D x=x+B u'+C v$. The change $x'=x+\alpha u'+\beta v$ preserves the brackets and changes the coefficients to $B+(g-1)\alpha$, $C+g\beta$. Thus the first can be eliminated if $g\ne1$ and the second if $g\ne0$. The rescaling $x'=s x,u'=t u,z'=st z,v'=st v,w'=s^2t w$ normalizes any remaining nonzero coefficient to one. In particular, when $g=0$ the coefficient of $v$ is multiplied by $1/t$.

On the one-dimensional quotient $\mathfrak n/(L+[\mathfrak n,\mathfrak n])$ the derivation acts as the identity. This fixes the scale of $D$ under equivalence of normalized pairs. The trace on $L$ is $2g+1$, so $g$ is invariant. At each exceptional value of $g$ the two forms are distinguished by whether the induced derivation on the abelianization $\mathfrak n/[\mathfrak n,\mathfrak n]$ is diagonalizable, since inner derivations vanish there.
\end{proof}
\begin{theorem}\label{norm55-16}
For $A_{5,5}$ put $x=e_4,u=e_3,v=e_5,z=e_2,w=e_1$. Then $L=\langle u,v\rangle$, and the pairs of Theorem~\ref{A55-15} have the following pairwise inequivalent representatives
\[
\begin{aligned}
\mathcal D x&=x+\varepsilon u,&\mathcal D u&=2b u,&\mathcal D v&=b v+\delta u,\\
\mathcal D z&=(1+b)z-\delta w,&\mathcal D w&=(1+2b)w.
\end{aligned}
\]
Here $(\varepsilon,\delta)=(0,0)$ for arbitrary $b\in\R$. The additional possibilities are $(b,\varepsilon,\delta)=(1/2,1,0),(0,0,1)$.
\end{theorem}
\begin{proof}
The nonzero brackets are $[u,x]=w$, $[x,v]=z$, $[z,v]=w$. After normalizing $a=1$ we have $\mathcal D v=bv+fu$, $\mathcal D u=2bu$. For $b\ne0$ the change $v'=v-(f/b)u$, $z'=z+(f/b)w$ preserves the brackets and eliminates $f$. For $b=0$ we retain this coefficient. Adding to $D$ a linear combination of $u,v$ eliminates the components of the image of $x$ along $z,w$ since $[u,x]=w$, $[v,x]=-z$. The image of $z$ is determined by applying the derivation to $[x,v]$. This leaves $\mathcal D x=x+hu$. The change $x'=x+\alpha u$ replaces $h$ by $h+(2b-1)\alpha$ and hence eliminates it if $b\ne1/2$. The rescaling $x'=s x,v'=t v,u'=t^2u,z'=st z,w'=st^2 w$ preserves the brackets and normalizes any nonzero residual coefficient to one, since $h$ is multiplied by $s/t^2$ and $f$ by $1/t$.

As above, the action on the one-dimensional quotient $\mathfrak n/(L+[\mathfrak n,\mathfrak n])$ fixes the scale. The trace on $L$ is $3b$, so $b$ is invariant. For $b=1/2$ and $b=0$ the diagonal and nondiagonal forms are distinguished by the Jordan form on the abelianization. This proves the assertion.
\end{proof}
In each case we obtain a one-parameter family and two additional classes. For $A_{5,5}$ the isotropy subalgebra is of type 3.3 when $b\ne0$, type 3.1 when $b=\delta=0$, and type 3.2 when $b=0,\delta=1$. All representatives are realized by the action of $N\rtimes\R$ on $N/\exp L$ described in Section~\ref{nil5-15}. The determinants in Theorems~\ref{A41-15} and~\ref{A55-15} remain nonzero for $t\ne0$. The finite transformations are derived in Section~\ref{finite17}.

\subsection{A common normalization for solvable effective pairs}\label{solvable-audit06}

\begin{lemma}\label{quotient-weight06}
Let $(\tL,\h)$ be an effective pair in the solvable part of the list, let $\mathfrak n$ be the nilradical of $\tL$, and put $L=\h\cap\mathfrak n$. Then isomorphisms of effective pairs preserve the type of the nilradical and the orbit of the subalgebra $L$ under its automorphism group. If $\dim\mathfrak n=5$, requiring a complementary generator $H\in\h$ to have weight one on $\mathfrak n/(L+[\mathfrak n,\mathfrak n])$ determines it up to addition of an element of $L$, provided that we use the same sign convention for the adjoint operator. Thus the similarity class of the operator on $L$ and the Jordan form of the induced operator on the abelianization $\mathfrak n/[\mathfrak n,\mathfrak n]$ are invariants of the normalized pair.
\end{lemma}
\begin{proof}
The nilradical is characteristic, and an isomorphism of pairs preserves $\h$, hence also their intersection. For $\dim\mathfrak n=5$ the quotient in question is one-dimensional by Lemma~\ref{nilabel14}. Two normalized generators can differ only by an element of $L$. Adding $l\in L$ changes the derivation by an inner derivation whose sign depends on the bracket convention. This inner derivation vanishes both on $L$, since $L$ is abelian, and on the abelianization. The assertion follows from Proposition~\ref{equiv-pair02}.
\end{proof}

We make the isomorphism criterion explicit for a five-dimensional nilradical. Let $H,H'$ be normalized generators of two pairs and put $D=\operatorname{ad}H|_{\mathfrak n}$ and $D'=\operatorname{ad}H'|_{\mathfrak n'}$, where $\mathfrak n'$ denotes the nilradical of the second pair. The pairs are isomorphic if and only if there are an isomorphism $\psi:\mathfrak n\to\mathfrak n'$ with $\psi(L)=L'$ and an element $l\in L'$ such that
\[
 \psi D\psi^{-1}=D'+\operatorname{ad}l|_{\mathfrak n'}.
\]
Indeed, an isomorphism of pairs maps $H$ to $H'+l$, since the weight normalization forces the coefficient of $H'$ to be one. Conversely, the assignments $v\mapsto\psi(v)$ and $H\mapsto H'+l$ preserve all brackets and map one isotropy subalgebra onto the other. Thus to prove inequivalence it suffices to find invariants distinguishing all the normal forms. There is no need to restrict $\psi$ to the identity component of the automorphism group.

\subsection{Distinguishing effective pairs}\label{unique-int11}

Let $\mathfrak n'=[\mathfrak n,\mathfrak n]$, let $c(\mathfrak n)$ denote the nilpotency class, and let $C_{\mathfrak n}(\mathfrak n')$ be the centralizer of the derived algebra. The following invariants, computed from the brackets of the nilradicals, distinguish all the types occurring in the solvable part of the list.
\begin{center}\small
\begin{tabular}{l|c|c|c|c}
$\mathfrak n$ & $c(\mathfrak n)$ & $\dim\mathfrak n'$ & $\dim Z(\mathfrak n)$ & $\dim C_{\mathfrak n}(\mathfrak n')$\\\hline
$\R^3$ &1&0&3&3\\
$A_{4,1}$ &3&2&1&3\\
$\mathfrak h_3\oplus\R$ &2&1&2&4\\
$A_{5,1}$ &2&2&2&5\\
$A_{5,2}$ &4&3&1&4\\
$A_{4,1}\oplus\R$ &3&2&2&4\\
$A_{5,5}$ &3&2&1&4\\
$A_{5,6}$ &4&3&1&3
\end{tabular}
\end{center}
The last column distinguishes $A_{5,2}$ and $A_{5,6}$, whose derived algebras and centers have the same respective dimensions. Thus we need only compare representatives with isomorphic nilradicals.

\paragraph{Additional invariants of the nilradicals.} Patera, Sharp, Winternitz, and Zassenhaus~\cite{patera76} computed independent invariants of the coadjoint representation for real Lie algebras of dimension at most five and for six-dimensional nilpotent Lie algebras. For an algebra $\mathfrak a$ with basis $u_1,\dots,u_m$ and $[u_i,u_j]=\sum_k c_{ij}^k u_k$, the number of functionally independent invariants on the regular locus equals its index
\begin{equation}\label{index07}
\operatorname{ind}\mathfrak a=m-\operatorname{rank}_{\R(\xi_1,\dots,\xi_m)}
\left(\sum_k c_{ij}^k\xi_k\right)_{i,j=1}^m.
\end{equation}
See \cite[p.~988, properties (a), (b), Tables~I and II]{patera76}. A change of basis and the corresponding change of variables preserve the rank of the skew-symmetric matrix. Thus the index is an invariant of the algebra, and the index of its nilradical is also an invariant of the effective pair. Formula~\eqref{index07} gives the following values.
\begin{center}\small
\begin{tabular}{l|c@{\qquad\qquad}l|c}
Nilradical & Index & Nilradical & Index\\\hline
$\R^3$ & 3 & $A_{5,1}$ & 3\\
$A_{4,1}$ & 2 & $A_{5,2}$ & 3\\
$\mathfrak h_3\oplus\R$ & 2 & $A_{5,3}$ & 3\\
$\R^5$ & 5 & $A_{5,4}$ & 1\\
$\mathfrak h_3\oplus\R^2$ & 3 & $A_{5,5}$ & 1\\
$A_{4,1}\oplus\R$ & 3 & $A_{5,6}$ & 1
\end{tabular}
\end{center}
In particular, the index distinguishes $A_{5,2}$ and $A_{5,6}$. For a fixed nilradical we now consider invariants of the isotropy subalgebra and the action of the complement.

\paragraph{\seriesid{R1}--\seriesid{R5}.} For the three-dimensional abelian nilradical in \seriesid{R1}, all operators representing the complement have only real eigenvalues, whereas in \seriesid{R2} some operators have nonreal eigenvalues. This is an invariant of the pair. The nilradical is the same in \seriesid{R3}--\seriesid{R5}, but the isotropy lines $L$ are distinguished by the following data.
\[
\begin{array}{c|cc}
 &\operatorname{rank}(\operatorname{ad}l|_{\mathfrak n}),\quad 0\ne l\in L&\dim(L\cap\mathfrak n')\\\hline
\seriesid{R3}&2&0\\
\seriesid{R4}&1&0\\
\seriesid{R5}&1&1
\end{array}
\]
None of these five families involves a continuous class parameter.

\paragraph{\seriesid{R6}--\seriesid{R7}.} In the notation of \eqref{heis4der13}, the linear forms $\alpha,\beta,\gamma$ on $Q=\h/L$ are determined by the actions on the respective one-dimensional spaces
\[
L,\qquad \mathfrak n/(L+Z(\mathfrak n)),\qquad Z(\mathfrak n)/\mathfrak n'.
\]
If $\beta,\gamma$ are linearly independent, then the equation $\alpha=A\beta+B\gamma$ uniquely determines two real parameters. No further permutation or rescaling of $(A,B)$ is possible.

If $\alpha=\beta$, each operator on $\mathfrak n/Z(\mathfrak n)$ has a single weight, and its nilpotent part in the basis $(U,V)$ is determined by the form $b$. An isomorphism of pairs changes this form only by an overall nonzero factor, since its direction is determined by the action on the characteristic subquotients together with $L$. If $\alpha+\beta=\gamma$, the analogous statement for the action on $Z(\mathfrak n)$ applies to the form $e$. In both cases $Q$ already has fixed coordinates $(\beta,\gamma)$, so one cannot identify nonzero forms by arbitrary coordinate changes on $Q$. For each of the forms $B_0,E_0$ in \seriesid{R6} we choose representatives as in \eqref{proj06}, where $t=\ln r$ and $u=\ln s$. These represent the zero form and each point of the real projective line exactly once. For $(A,B)=(1,0)$ the choice concerns $B_0$, with $E_0=0$. For $(A,B)=(-1,1)$ it concerns $E_0$, with $B_0=0$. For all other $(A,B)\in\R^2$ both forms vanish.

In \seriesid{R7} we have $\beta=\gamma$. On the two-dimensional quotient $\mathfrak n/(L+\mathfrak n')$, the nilpotent part of the operator determines a nonzero form $d$ up to a scalar. Since $\beta,d$ are independent, the coefficient $A$ of $\beta$ in the decomposition $\alpha=A\beta+\lambda d$ is independent of the choice of a nonzero representative of the direction of $d$. Normalizing $\lambda=1$ leaves no further identifications among values of $A\in\R$. The condition $\beta=\gamma$ distinguishes \seriesid{R7} from the entire family \seriesid{R6}.

\paragraph{\seriesid{R8}.} On $L$ we have the normalized operator $A$ of Theorem~\ref{A51-13}. As representatives of the similarity classes of real $2\times2$ matrices we take the matrices in \eqref{matrix-canon06}, with real parameters unless otherwise specified. Lemma~\ref{quotient-weight06} rules out rescaling the matrices by a common nonzero factor. A nonzero class $b_0$ in $L/(A-I)L$ exists only if $1$ is an eigenvalue. For a diagonal matrix we choose one of the corresponding coordinate vectors (the first if $A=I$), and for a Jordan block with $\lambda=1$ we choose the second coordinate vector. In every case $b_0=0$ is also allowed. For nonreal eigenvalues $b_0=0$ is mandatory.

Indeed, if $\dim L/(A-I)L=1$, rescaling $T$ absorbs the magnitude of the nonzero class, while for $A=I$ the centralizer of $A$ is $GL(L)$ and acts transitively on nonzero vectors. The zero and nonzero classes are distinguished by whether there exists a normalized $H\in\h\setminus\mathfrak n$ whose derivation has an eigenvector of weight $1$ outside $L+\mathfrak n'$. In fact, after eliminating the central component of the image of $T$, the condition becomes $b+(A-I)u=0$ for some $u\in L$. By Lemma~\ref{quotient-weight06} this condition is independent of the choice of normalized coordinates. For example, $A=I$ and $A=2I$ give nonisomorphic effective pairs even though their isotropy subalgebras are isomorphic.

\paragraph{\seriesid{R9}--\seriesid{R12}.} For $\mathfrak n=A_{5,2}$ the four-dimensional abelian ideal $W$ of Theorem~\ref{A52-14} is characteristic. The planes $L_{34}$ and $L_{24}$ differ in the dimension of their intersection with $\gamma_3(\mathfrak n)=\langle e_1,e_2\rangle$, which is $0$ and $1$, respectively. The normalized operator $B(u)=[u,H]$ has weight $b$ on $W/JW$, so $b$ is invariant. The zero and nonzero residual classes in \eqref{A52-quot04} are distinguished by the existence of a normalized $H\in\h\setminus\mathfrak n$ and a vector $E\in\mathfrak n\setminus W$ satisfying $[E,H]=E$. In the diagonal basis of the proof of Theorem~\ref{A52-14} every candidate has the form $E=c(e_5+v)$, with $c\ne0$ and $v\in W$. Replacing $H$ by $H+l$ for $l\in L$ changes the residual term $u$ to $u-Jl$. Thus the condition is equivalent to the vanishing of the class of $u$ in \eqref{A52-quot04}. This distinguishes the additional cases both for $b=-2,-1$ and for $b=1$ without requiring a choice of semisimple part on the entire algebra. Thus all $b\in\R$ occur, and the only additional discrete parameters are those listed in the summary. Values of $b$ for different planes are never identified.

\paragraph{\seriesid{R13}--\seriesid{R19}.} For $A_{4,1}\oplus\R$ the trace of the normalized derivation on $L$ is $2g+1$, and for $A_{5,5}$ it is $3b$. Thus the pair uniquely determines the corresponding real parameter ($g$ or $b$). At each exceptional value $g=1,0$ or $b=1/2,0$ a nonzero off-diagonal coefficient produces a Jordan block on the abelianization that is absent from the basic diagonal form at the same parameter value. Lemma~\ref{quotient-weight06} therefore distinguishes these pairs. For $A_{5,6}$ Theorem~\ref{A56-14} gives a single class with no additional parameters.

\subsection{Integration for the four-dimensional filiform nilradical}\label{filiform-int11}
We derive explicit finite transformations from the model $N=\R\ltimes\R^3$, where $\exp(tD)$ acts on $\R^3=\langle e_2,e_3,e_4\rangle$ with $De_2=e_3,De_3=e_4,De_4=0$. The complement acts by the scale factors $a,b>0$ on $e_1,e_2$ and by $ab,a^2b$ on $e_3,e_4$. Write the left factor in $N$ as $(t_0,p,q,r_0)$.
\begin{align}
L=\R e_1:\qquad u'&=bu+p,\quad v'=abv+t_0bu+q,\nonumber\\
 w'&=a^2bw+t_0abv+\tfrac12t_0^2bu+r_0;\label{filiform-1-13}\\
L=\R e_2:\qquad x'&=ax+t_0,\quad y'=aby+q-px',\nonumber\\
 z'&=a^2bz+r_0-qx'+\tfrac12p(x')^2;\label{filiform-2-13}\\
L=\R e_3:\qquad x'&=ax+t_0,\quad y'=by+p,\nonumber\\
 z'&=a^2bz+r_0-qx'+\tfrac12p(x')^2.\label{filiform-3-13}
\end{align}
For the first form a pair is regular precisely when $\Delta u\ne0$ and $2\Delta u\Delta w-(\Delta v)^2\ne0$. The second invariant is multiplied by $a^2b^2$. For the second form the conditions are $\Delta x\ne0$ and $\Delta z+\tfrac12\Delta x(y_1+y_2)\ne0$, with the second expression multiplied by $a^2b$. For the third form $\Delta x\ne0$ and $\Delta y\ne0$ suffice. These assertions also follow by solving the linear equations for the parameters once the scale factors are known.

\subsection{Integration for \texorpdfstring{$A_{5,1}$}{A(5,1)}}\label{A51-int11}
In coordinates $(x,w)\in\R\times\R^2$, let $b_0$ denote the chosen representative of the class $b$ in Theorem~\ref{A51-13}. The transformations are given by
\begin{equation}\label{A51finite13}
 \begin{split}
 x'&=rx+c_0,\\
 w'&=r\exp((\ln r)A)w+xv+d_0\\
 &\quad-\frac{x^2}{2}r\exp((\ln r)A)\int_0^{\ln r}\exp(t(I-A))b_0\,dt,
 \end{split}
\end{equation}
where $r>0$, $v,d_0\in\R^2$, and $c_0\in\R$. To obtain this formula we use the group law
$(x,u,z)(x',u',z')=(x+x',u+u',z+z'+xu')$ in $N$. The cosets $g\exp L$ have coordinates $(x,w)$, where $w=z-xu$. Left translations yield the arbitrary terms $xv+d_0$, and the vector field corresponding to $-H$ is $x\partial_x+((I+A)w-x^2b_0/2)\partial_w$. Its flow gives the integral in \eqref{A51finite13}. Two distinct values of $x$ determine $r,c_0$ uniquely from the first coordinates of the images, and interpolation then determines $v,d_0$.

\subsection{Integration for \texorpdfstring{$A_{5,6}$}{A(5,6)}}\label{A56-int11}
An explicit realization is furnished by the following basis of vector fields.
\[
\begin{aligned}
 e_1&={\partial_z},& e_2&=-x{\partial_z},&e_3&={\partial_y}+\tfrac12x^2{\partial_z},\\
 e_4&=-x{\partial_y}+(y-\tfrac16x^3){\partial_z},&e_5&={\partial_x},&D&=x{\partial_x}+3y{\partial_y}+5z{\partial_z}.
\end{aligned}
\]
These fields satisfy the stated bracket relations. Their flows, taken first for $D$ and then for $e_4,e_3,e_2,e_1,e_5$ in order, yield the transformations
\begin{equation}\label{A56finite14}
 \begin{split}
 x'&=rx+a,\\
 y'&=r^3y-trx+u,\\
 z'&=r^5z+tr^3y-\tfrac16tr^3x^3+\tfrac12ur^2x^2+vx+w.
 \end{split}
\end{equation}
Here $r>0$ on the identity component and $a,t,u,v,w\in\R$. The free parameter $x$ absorbs the term linear in $v$ arising from composition of the flows. If $x_1\ne x_2$, the parameters are uniquely recovered in succession from the two equations for $x'$, the two for $y'$, and the two for $z'$. The identity component preserves the sign of $x_1-x_2$. The isotropy subalgebra has weights $4,2$ and is of type 3.3 with $p=1/2$.

\subsection{Integration for \texorpdfstring{$A_{5,2}$}{A(5,2)}}\label{A52-int11}
\paragraph{Finite transformations.} For both planes $r>0$, $a\in\R$, and $x'=rx+a$. For $L_{34}$ take an arbitrary polynomial $P(x)$ of degree at most two and an arbitrary constant $d_0$.
\begin{equation}\label{A52finite34}
 \begin{split}
 y'&=r^{b+2}y+P(x)+\eta_y,\\
 z'&=r^{b+3}z-r\int_0^xP(s)\,ds+d_0+\eta_z.
 \end{split}
\end{equation}
For $L_{24}$ put $P(x)=p+qx$ and choose $m,d_0$ independently.
\begin{equation}\label{A52finite24}
 \begin{split}
 y'&=r^{b+1}y+p+qx+\eta_y,\\
 z'&=r^{b+3}z+r^2\left(\tfrac12px^2+\tfrac16qx^3\right)+mx+d_0+\eta_z.
 \end{split}
\end{equation}
For ${\mathfrak d(b)}$ both formulas have $\eta_z=0$ and $\eta_y=-\varepsilon\ln r$, where a nonzero $\varepsilon$ is allowed only in the corresponding exceptional case of Theorem~\ref{A52-14}. For ${\mathfrak d_*}$ set $b=1$ and take the additional terms
\[
\begin{array}{c|cc}
 &\eta_y&\eta_z\\\hline
 L_{34}&\tfrac16r^3x^3\ln r&-\tfrac1{24}r^4x^4\ln r\\
 L_{24}&-\tfrac12r^2x^2\ln r&-\tfrac1{24}r^4x^4\ln r
\end{array}
\]
In all cases there are six independent parameters. For distinct $x_i$ the first equations uniquely determine $r,a$ provided that the order of the first coordinates is preserved. In \eqref{A52finite34} the remaining four parameters are uniquely recovered from two values of $P$ and two values of its antiderivative with an arbitrary constant. Indeed, in the homogeneous problem $P(x)=k(x-x_1)(x-x_2)$ and the difference of the values of the antiderivative is $-k(x_2-x_1)^3/6$. In \eqref{A52finite24} we first determine $p,q$ and then $m,d_0$.

To verify the finite transformations we list the fields of the nilradical in the order $e_1,\ldots,e_5$.
\[
\begin{array}{c|cc}
 &L_{34}&L_{24}\\\hline
 e_1&{\partial_z}&{\partial_z}\\
 e_2&{\partial_y}-x{\partial_z}&-x{\partial_z}\\
 e_3&-x{\partial_y}+\tfrac12x^2{\partial_z}&{\partial_y}+\tfrac12x^2{\partial_z}\\
 e_4&\tfrac12x^2{\partial_y}-\tfrac16x^3{\partial_z}&-x{\partial_y}-\tfrac16x^3{\partial_z}\\
 e_5&{\partial_x}&{\partial_x}
\end{array}
\]
For ${\mathfrak d(b)}$ we adjoin $D=x{\partial_x}+(b+2)y{\partial_y}+(b+3)z{\partial_z}-\varepsilon {\partial_y}$ or $D=x{\partial_x}+(b+1)y{\partial_y}+(b+3)z{\partial_z}-\varepsilon {\partial_y}$, respectively. In the exceptional cases the coefficient of $y\partial_y$ vanishes and the field $D+\varepsilon e_j$ vanishes at the origin. For ${\mathfrak d_*}$ set $b=1$ and $\varepsilon=0$, and add to $D$ the field $x^3{\partial_y}/6-x^4{\partial_z}/24$ for $L_{34}$ or $-x^2{\partial_y}/2-x^4{\partial_z}/24$ for $L_{24}$. These terms commute with the corresponding dilation field, giving the logarithmic terms upon integration. Direct computation verifies all the brackets. The isotropy subalgebras are of type 3.3 with weights $(b+1,b)$ for $L_{34}$ and $(b+2,b)$ for $L_{24}$ (for ${\mathfrak d_*}$ take $b=1$). The two weights never vanish simultaneously, and their ratio is normalized according to the convention for type 3.3.

\subsection{A logarithmic realization with Heisenberg isotropy}\label{logmodel15}
In Theorem~\ref{A55-15} set $a=f=1$ and $b=h=k=m=0$. In suitable coordinates take the fields
\[
\begin{aligned}
 e_1&=\partial_z,\quad e_2=\partial_y,\quad e_3=-x\partial_z,\quad e_4=\partial_x,\\
 e_5&=x\partial_y+y\partial_z,\\
 D&=-x\partial_x-y\partial_y-z\partial_z+y\partial_z.
\end{aligned}
\]
Their brackets agree with the derivation in Theorem~\ref{A55-15}. Integrating and composing the flows yields the transformations of family \seriesid{R18}, namely $\mathcal G_{0,0,1}$ with $p=s$, $d=B$, $q=w$, $a=A$, and $c=C$.
\begin{equation}\label{loggroup15}
\begin{aligned}
 x'&=rx+A,\\
 y'&=ry+sx+B,\\
 z'&=rz+(s-r\ln r)y+wx+C,
 \end{aligned}\qquad r>0.
\end{equation}
All parameters $r,s,w,A,B,C$ are real. Indeed, denoting the linear part by $M(r,s,w)$, we obtain
\[
 M(R,S,W)M(r,s,w)=M(Rr,Rs+Sr,Rw+(S-R\ln R)s+Wr).
\]
Invertibility follows from $\det M=r^3\ne0$. Composition and inversion preserve the form of the arbitrary constant terms. For any source pair with $x_1\ne x_2$ and any target pair with the same sign of the difference of the first coordinates, we determine $r,A$ uniquely, then $s,B$, and finally $w,C$. Thus the group \eqref{loggroup15} acts sharply transitively on each of the two open orbits of ordered pairs given by $x_1<x_2$ and $x_1>x_2$.

This example shows that nondiagonal derivations are essential even in determining the type of the isotropy subalgebra. For $b=0$ and $f\ne0$ we obtain the Heisenberg algebra.

\subsection{Finite transformations for two five-dimensional nilradicals and verification of composition}\label{finite17}
We derive the finite transformations \seriesid{R13}--\seriesid{R18} for the normal forms of Theorems~\ref{norm41-16} and~\ref{norm55-16}, including the cases of coincident eigenvalues.

\begin{theorem}\label{finite41-17}
Let $(g,\varepsilon,\delta)$ be one of the triples $(g,0,0)$ with $g\in\R$, $(1,1,0)$, or $(0,0,1)$ of Theorem~\ref{norm41-16}. Then the corresponding local action has the following finite form, where $r>0$, $t=\ln r$, $R=r^{1+g}$, and $S=r^{2+g}$.
\begin{equation}\label{finite41formula17}
\begin{aligned}
 x'&=rx+a,\\
 y'&=Ry+px+b-\tfrac12\varepsilon r^2tx^2,\\
 z'&=Sz+\tfrac12aRy+qx+c\\
 &\quad-\bigl(\tfrac14a\varepsilon+\tfrac12\delta\bigr)r^2tx^2-\tfrac1{12}\varepsilon r^3tx^3.
\end{aligned}
\end{equation}
Here $a,b,c,p,q\in\R$. For each fixed triple $(g,\varepsilon,\delta)$ the group acts sharply transitively on each of the two regions of ordered pairs distinguished by the sign of the nonzero difference $x_1-x_2$.
\end{theorem}

\begin{theorem}\label{finite55-17}
Let $(b,\varepsilon,\delta)$ be one of the triples $(b,0,0)$ with $b\in\R$, $(1/2,1,0)$, or $(0,0,1)$ of Theorem~\ref{norm55-16}. Then the corresponding local action has the following finite form, where $r>0$, $t=\ln r$, $R=r^{1+b}$, and $S=r^{1+2b}$.
\begin{equation}\label{finite55formula17}
\begin{aligned}
 x'&=rx+a,\\
 y'&=Ry+px+d,\\
 z'&=Sz+(Rp/r-\delta rt)y+\tfrac12\varepsilon r^2tx^2+qx+c.
\end{aligned}
\end{equation}
Here $a,c,d,p,q\in\R$. The group acts sharply transitively on each of the two regions of ordered pairs distinguished by the sign of the nonzero difference $x_1-x_2$.
\end{theorem}

\begin{proof}[Proof of Theorems~\ref{finite41-17} and~\ref{finite55-17}]
Write $(X,U,V,Z,W)$ for the adapted bases of Theorems~\ref{norm41-16} and~\ref{norm55-16}. In the first case the nonzero brackets are $[X,U]=Z$ and $[X,Z]=[X,V]=W$. In the second they are $[U,X]=W$, $[X,V]=Z$, and $[Z,V]=W$. In both cases $L=\langle U,V\rangle$ and the nilradical has nilpotency class three. On $N/\exp L$ choose the representative $\exp(xX+yZ+zW)$. In exponential coordinates of the first kind multiplication in $N$ is given by the truncated Baker--Campbell--Hausdorff formula
\[
 \mathcal B(A,B)=A+B+\tfrac12[A,B]+\tfrac1{12}[A-B,[A,B]].
\]
Let $Q=(q_x,q_u,q_v,q_z,q_w)$ be an arbitrary vector in the adapted basis of the nilradical. Since the coordinates $q_u,q_v$ are additive in both algebras, right multiplication by $\exp(-q_uU-q_vV)$ takes $\exp Q$ to the unique representative of its coset with zero $U,V$-coordinates. The quotient coordinates $(x,y,z)$ are given by
\begin{align*}
 \pi_{41}(Q)&=(q_x,\ q_z-\tfrac12 q_xq_u,\ q_w-\tfrac12 q_xq_v-\tfrac1{12}q_x^2q_u),\\
 \pi_{55}(Q)&=(q_x,\ q_z-\tfrac12 q_xq_v,\ q_w+\tfrac12(q_xq_u-q_zq_v)+{\tfrac16}q_xq_v^2).
\end{align*}
Indeed, in the second case, for $B=-q_uU-q_vV$ we have $[Q,B]=-q_xq_vZ+(q_xq_u-q_zq_v)W$ and $[Q-B,[Q,B]]=2q_xq_v^2W$. This accounts for the coefficient $2/12=1/6$. For example, $\mathcal B(X,V)=X+V+Z/2+W/12$ and $\pi_{55}(\mathcal B(X,V))=(1,0,0)$. In both cases uniqueness of the representative gives $\pi(\mathcal B(Q,l))=\pi(Q)$ for $l\in L$.
Let $A=aX+p_0U+q_0V+B Z+C W$ be an arbitrary element of the nilradical. In both cases the action of $\exp(A)\exp(tD)$ on these cosets is given by
\begin{equation}\label{bch-real17}
 (x',y',z')=\pi\bigl(\mathcal B(A,\exp(t\mathcal D)(xX+yZ+zW))\bigr).
\end{equation}
For the normalized triples $(g,\varepsilon,\delta)$ and $(b,\varepsilon,\delta)$ the exponential of the derivation applied to the chosen representative gives, respectively,
\begin{align*}
 &rxX+\varepsilon trxU+\delta trxV+RyZ+SzW,\\
 &rxX+\varepsilon trxU+RyZ+(Sz-\delta rty)W.
\end{align*}
Substitution into \eqref{bch-real17} yields \eqref{finite41formula17} after the invertible change of free parameters
\[
\begin{gathered}
 p=-rp_0,\quad b=B-ap_0/2,\\
 q=-r(q_0+B/2+ap_0/4),\quad c=C-aq_0/2-a^2p_0/12.
\end{gathered}
\]
For \eqref{finite55formula17} the change of parameters is
\[
 p=-rq_0,\quad d=B-aq_0/2,\quad q=r(p_0+q_0^2/2),\quad
 c=C-Bq_0/2+ap_0/2+aq_0^2/6.
\]
These changes are bijective for $r>0$. Closure under composition and existence of inverses follow from the construction of the action of $N\rtimes\R$ on the coset space, since the normalized derivations preserve $L$.

Given distinct first coordinates $x_i$ and two images with the same sign of the difference, we first recover $r,a$ uniquely. In both formulas the system for $y'_i$ is linear in the two unknown coefficients ($p,b$ or $p,d$) with determinant $x_1-x_2$. Once these are known, the system for $z'_i$ is linear in $q,c$ with the same determinant. Thus in either region exactly one transformation takes any given pair to any other.
\end{proof}

\paragraph{Verification of the formulas.} Associativity of $\mathcal B$ follows from the Baker--Campbell--Hausdorff formula and invariance of $\pi$ from the definition of the coset coordinates. Moreover, the determinant of the evaluation matrix at the pair $(0,0,0),(1,0,0)$ in parameters $(a,p_0,q_0,B,C,t)$ is $1$ in both cases, with the indicated coordinate order. Completeness follows from the structural restrictions and normalizations proved above.

\paragraph{Commutation relations.}
Independently of the analysis of the nilradicals, we differentiate the finite transformations in each row with respect to the six independent parameters at the identity. Let $X_1,\ldots,X_6$ denote the resulting fields and $M$ their evaluation matrix at two points. For each pair $i<j$ we compute the column $b_{ij}$ of values of $[X_i,X_j]$ at the same two points and verify the identity of vector fields
\[
 [X_i,X_j]=\sum_{k=1}^6 (M^{-1}b_{ij})_k X_k.
\]
Since $M$ is nonsingular, the coefficients of the bracket in this basis are uniquely determined. We choose the origin as the first point and a second point making the determinant nonzero. The second point is $(1,0,0)$ except in the following cases. For \seriesid{N6}, \seriesid{N7}, \seriesid{R2}, \seriesid{R5}, and \seriesid{R6} we take $(1,1,0)$, for \seriesid{R1} we take $(1,1,1)$, and for \seriesid{R3} and \seriesid{R4} we take $(1,0,1)$. Coordinates in each row follow the order of the corresponding formula. In particular, for \seriesid{R6} we use $(v,w,z)$.

Substituting the fields in this identity verifies closure under the bracket for all families, including the additional parameter cases. The following table gives the determinants at the chosen pairs in the bases of Sections~\ref{nonres-finite07} and~\ref{finite-to-pairs06}. The columns correspond to the fields. The first three rows give the coordinates at the origin and the next three those at the second point. For \seriesid{R2} the translations appear in the order $x,y,z$. A basis change by $C$ multiplies the determinant by $\det C$.
\begin{center}\small
\begin{tabular}{p{58mm}|p{56mm}}
Families & Determinants\\\hline
\seriesid{N1}, \seriesid{N2}, \seriesid{N3} & ${-2,-2,2k}$\\
\seriesid{N4}--\seriesid{N7} & ${2,6,-2,-2}$\\
\seriesid{R1}--\seriesid{R5} & ${-1,-1,2,-1,-1}$\\
\seriesid{R6} (all subfamilies), \seriesid{R7}, \seriesid{R8} & ${1,-1,-1}$\\
\seriesid{R9}, \seriesid{R11} (including the special class) & ${1/12}$\\
\seriesid{R10}, \seriesid{R12} (including the special class) & $-1$\\
\seriesid{R13}--\seriesid{R18} & ${1}$\\
\seriesid{R19} & ${-1}$
\end{tabular}
\end{center}
The condition $k\ne0$ in \seriesid{N3} ensures that the determinant is nonzero throughout the parameter range. Thus the chosen pair is regular in every row. We establish the correspondence between the finite transformations and the effective pairs below. For \seriesid{R13}--\seriesid{R18} it also follows directly from \eqref{bch-real17}.

\paragraph{Composition of finite transformations.}
We check closure under composition directly from the formulas in the summary. For \seriesid{R1} and \seriesid{R2} it follows from the composition law for real or complex affine transformations. In the remaining rows we use polynomial identities in the space coordinates. We compare the composite with the formula in the same row, recovering the parameters from the coefficients of the polynomial. We treat scale factors and their logarithms as symbols subject to the relations imposed by the weights. For scale factors $r,s>0$ we use $\ln(rs)=\ln r+\ln s$ and $(rs)^a=r^as^a$. For instance, in \seriesid{R9}--\seriesid{R12} we first subtract the prescribed logarithmic term from the second coordinate. The remaining polynomial determines the coefficients of the third coordinate up to the free linear and constant terms specified in each row. We check equality of all coefficients, including the leading ones.

In \seriesid{R8} put $M(r)=r\exp((\ln r)A)$ and $K(r)=-M(r)J(r)/2$. Splitting the integral defining $J$ gives
\[
 J(rs)=J(s)+\exp((\ln s)(I-A))J(r).
\]
Hence $M(rs)=M(r)M(s)$ and
\begin{equation}\label{cocycle04}
 K(rs)=M(r)K(s)+s^2K(r).
\end{equation}
If $g_i$ have parameters $(r_i,c_i,v_i,d_i)$, then the composite $g_1\circ g_2$ has scale factor $r_1r_2$, first-coordinate shift $r_1c_2+c_1$, and coefficients
\[
 \begin{aligned}
 v&=M(r_1)v_2+2r_2c_2K(r_1)+r_2v_1,\\
 d&=M(r_1)d_2+c_2^2K(r_1)+c_2v_1+d_1.
 \end{aligned}
\]
The quadratic coefficient equals $K(r_1r_2)$ by \eqref{cocycle04}.

Substitution verifies the composition identities for all 23 parameter cases in the solvable part, using the matrix identity above for $R_8$. Thus all the solvable families listed are closed under composition. Unit scale factors and zero free shifts give the identity. Since the orbit map is nonsingular, the images of a regular pair uniquely determine the parameters near the identity as analytic functions of the images. In particular, the parameters of a composite depend smoothly on those of its factors. The inverse function theorem gives a solution of the equation for the inverse near the identity.

\subsection{Correspondence between finite transformations and effective pairs}\label{finite-to-pairs06}
To identify the effective pair of each action, we compute the brackets of the basis fields and the isotropy subalgebra at the origin. For a parameter $\theta$ in a finite transformation, let $F_\theta$ denote the vector field obtained by differentiating with respect to $\theta$ at the identity. For a positive scale factor $r$ we differentiate with respect to $\ln r$ at $r=1$, and for the remaining free parameters we differentiate at zero. Direct differentiation yields the following bases, ordered and signed to agree with the brackets in the corresponding theorems.

\begin{longtable}{>{\raggedright\arraybackslash}p{29mm}|>{\raggedright\arraybackslash}p{101mm}}
Family & Vector fields corresponding to the abstract basis\\\hline\endfirsthead
Family & Basis of vector fields (continued)\\\hline\endhead
\seriesid{R1} & $(F_{b_1},F_{b_2},F_{b_3},-F_{\ln r_1},-F_{\ln r_2},-F_{\ln r_3})$.\\\hline
\seriesid{R2} & The three real translation fields followed by the negatives of the derivatives with respect to $\ln r,\ln|s|,\arg s$.\\\hline
\seriesid{R3}--\seriesid{R5} & $(e_1,e_2,e_3,e_4,D_1,D_2)$:
$\bigl(F_{t_0},F_p,-F_q,F_{r_0},-F_{\ln a},-F_{\ln b}\bigr)$.\\\hline
\seriesid{R6} & $(U,V,Z,C,D_1,D_2)$:
$\bigl(F_t,F_p,-F_{h_0},-F_q,-F_{\ln r},-F_{\ln s}\bigr)$;
here $t$ denotes the free coefficient of $v$, distinct from the logarithm of the scale factor.\\\hline
\seriesid{R7} & $(U,V,Z,C,D_1,D_2)$:
$\bigl(-F_t,F_p,F_{h_0},F_q,-F_{\ln r},-F_\eta\bigr)$.\\\hline
\seriesid{R8} & $T=F_{c_0},\ U_i=-F_{v_i},\ Z_i=-F_{d_{0i}},\ H=-F_{\ln r}$.\\\hline
\seriesid{R9}, \seriesid{R11} & For $P_2(x)=p_0+p_1x+p_2x^2$,
$\begin{gathered}(e_1,e_2,e_3,e_4,e_5,D)=\\ (F_{d_0},F_{p_0},-F_{p_1},F_{p_2}/2,F_a,F_{\ln r}).\end{gathered}$\\\hline
\seriesid{R10}, \seriesid{R12} & $(e_1,e_2,e_3,e_4,e_5,D)$:
$\bigl(F_{d_0},-F_m,F_p,-F_q,F_a,F_{\ln r}\bigr)$.\\\hline
\seriesid{R13}--\seriesid{R15} & $(X,U,V,Z,W,D)$:
$\bigl(-F_a,F_p,F_q,-F_b+F_q/2,-F_c,-F_{\ln r}\bigr)$.\\\hline
\seriesid{R16}--\seriesid{R18} & $(X,U,V,Z,W,D)$:
$\bigl(-F_a,-F_q,F_p,-F_d,-F_c,-F_{\ln r}\bigr)$.\\\hline
\seriesid{R19} & $(e_1,e_2,e_3,e_4,e_5,D)$:
$\bigl(F_w,-F_v,F_u,F_t,F_a,F_{\ln r}\bigr)$.
\end{longtable}
In \seriesid{R9}--\seriesid{R12} with nonzero $\varepsilon$, the third basis vector of the isotropy subalgebra should be $H=D+\varepsilon e_2$ (for $L_{34}$) or $H=D+\varepsilon e_3$ (for $L_{24}$), in agreement with the proof of Theorem~\ref{A52-14}. In \seriesid{R8} we differentiate the matrix exponential and integral using $M(1)=I$, $\frac{d}{dt}M(e^t)|_{t=0}=I+A$, and $\frac{d}{dt}J(e^t)|_{t=0}=b_0$.

For example, in \seriesid{R6} with coordinates $(v,w,z)$ these formulas give $U=v\partial_z$, $V=\partial_v$, $Z=-\partial_z$, $C=-\partial_w$, and $[U,V]=Z$. For $D_1=-F_{\ln r}$ and $D_2=-F_{\ln s}$ direct calculation recovers all coefficients of \eqref{heis4der13}, including the signs of the forms $b,e$. The isotropy subalgebra at the origin is $\langle U,D_1,D_2\rangle$.

For \seriesid{R13}--\seriesid{R15} in the coordinates of \eqref{finite41formula17} we obtain
\[
\begin{gathered}
X=-\partial_x-y\partial_z/2,\quad U=x\partial_y,\quad V=x\partial_z,\\
Z=-\partial_y+x\partial_z/2,\quad W=-\partial_z,\\
D=-x\partial_x-\bigl((1+g)y-\varepsilon x^2/2\bigr)\partial_y\\
\hphantom{D={}}-\bigl((2+g)z-\delta x^2/2-\varepsilon x^3/12\bigr)\partial_z.
\end{gathered}
\]
Their brackets are precisely those in Theorem~\ref{norm41-16}, and $U,V,D$ vanish at the origin. In particular, in the basic diagonal case \seriesid{R13} the substitution $\widetilde z=z-xy/2$ transforms \eqref{finite41formula17} into $x'=rx+a$, $y'=r^{g+1}y+p+qx$, $\widetilde z'=r^{g+2}\widetilde z-rqx^2/2+vx+w$ after relabeling the free coefficients.

After differentiating the finite transformations, we verify the brackets of the resulting fields against the prescribed structure constants of the abstract effective pairs. In each row we also verify that the three specified isotropy fields vanish at the origin, that the evaluation matrix there has rank three, and that the evaluation matrix at a regular pair has rank six. These checks cover 23 parameter cases (including two exceptional cases of \seriesid{R6} and one additional case each of \seriesid{R9} and \seriesid{R10}), hence 345 bracket identities. Together with the composition check in the preceding section, this identifies all the listed solvable actions with their stated effective pairs. Section~\ref{nonres-finite07} gives the analogous verification for the nonsolvable actions.

\subsection{Completion of the classification of solvable actions}
\begin{theorem}\label{solvable-list06}
Let a solvable six-dimensional real Lie algebra define an effective locally sharply doubly transitive analytic action on a three-dimensional manifold in the sense of Theorem~\ref{criterion01}. Then the action is locally equivalent to one of the actions \seriesid{R1}--\seriesid{R19} of Section~\ref{summary17}. With the normalizations \eqref{proj06} and \eqref{matrix-canon06} and the discrete parameters specified there, the representative is unique.
\end{theorem}
\begin{proof}
By Theorem~\ref{nilfilter13} the dimension of the nilradical is one of $3,4,5$. In dimension $3$ we apply Theorem~\ref{nil3-13}. In dimension $4$ the abelian type is excluded, and Theorems~\ref{filiform13} and~\ref{heis4-13} treat the two remaining types. In dimension $5$ we use the list of nine nilpotent Lie algebras derived in Section~\ref{niltypes21}. Theorem~\ref{nilfilter13} excludes the abelian type, Lemma~\ref{2stepfilter13} the two Heisenberg types, and Theorem~\ref{A53-14} the type $A_{5,3}$. Theorems~\ref{A51-13}, \ref{A52-14}, \ref{norm41-16}, \ref{norm55-16}, and \ref{A56-14} cover the remaining five types. The preceding sections establish existence of the stated actions, and the invariants above show that no two representatives are equivalent. Section~\ref{finite-to-pairs06} identifies the finite transformations with the effective pairs.
\end{proof}

{\color{black}

\section{Completeness of the classification and uniqueness of representatives}\label{complete21}
The table summarizes the case analysis. In its first five rows $\mathfrak r$ denotes the radical and $\mathfrak s$ a Levi subalgebra. The remaining rows specify the nilradical of the solvable algebra. We write $J$ for its derived algebra and put $Q=\tL/\mathfrak n$. The last column refers to the results proved above.

\begin{longtable}{>{\raggedright\arraybackslash}p{40mm}|>{\raggedright\arraybackslash}p{66mm}|p{26mm}}
Case & Outcome & Reference\\\hline\endfirsthead
Case & Outcome & Reference\\\hline\endhead
$\mathfrak r=0$ & Conjugate isotropy subalgebras intersect nontrivially & Lemma~\ref{rad6-13}\\
$\dim\mathfrak r=3$ & The image of the isotropy subalgebra in $\mathfrak s$ has dimension two, and $\mathfrak s=\mathfrak{sl}_2(\R)$ & Lemma~\ref{rad6-13}\\
$\mathfrak r=V_3$ & Excluded because both isotropy subalgebras contain a common lift of a Cartan element & \S\ref{proof:n12}\\
$\mathfrak r=V_2\oplus V_1$ & The abelian and Heisenberg cases give $N_1,N_2$. The scalar action on $V_2$ gives $N_3,N_4,N_5,N_7$ & \S\ref{proof:n12}, \S\ref{proof:n3457}\\
$\mathfrak r=V_1^{\oplus3}$ & The only possible radical is $\mathfrak{aff}(\R)\oplus\R$, giving $N_6$ & \S\ref{proof:n6}\\\hline
$\dim\mathfrak n<3$ or $=6$ & If $\dim\mathfrak n<3$ then $\dim Q>3$. If $\dim\mathfrak n=6$ then $\h=\tL$ & Theorem~\ref{nilfilter13}\\
$\mathfrak h_3$ & Too few independent weights & Theorem~\ref{nil3-13}\\
$\R^3$ & Real weights or a complex conjugate pair, $R_1,R_2$ & Theorem~\ref{nil3-13}\\
$\R^4,\R^5$ & The nonzero subalgebra $L$ lies in the center & Theorem~\ref{nilfilter13}\\
$A_{4,1}$ & Three noncentral weight lines, $R_3$--$R_5$ & Theorem~\ref{filiform13}\\
$\mathfrak h_3\oplus\R$ & Two actions on the two-dimensional quotient, $R_6,R_7$ & Theorem~\ref{heis4-13}\\
$\mathfrak h_3\oplus\R^2$, $\mathfrak h_5$ & The image of the conjugate plane in $\mathfrak n/L$ has dimension at most one & Lemma~\ref{2stepfilter13}\\
$A_{5,3}$ & If $\dim(L+J)=4$ and $L\cap Z(\mathfrak n)=0$, the plane cannot be abelian & Theorem~\ref{A53-14}\\
$A_{5,1}$ & One orbit of planes, a matrix and a cokernel class, $R_8$ & Theorem~\ref{A51-13}\\
$A_{5,2}$ & Two planes and two types of extensions, $R_9$--$R_{12}$ & Theorem~\ref{A52-14}\\
$A_{4,1}\oplus\R$ & One orbit of planes, $R_{13}$--$R_{15}$ & Theorems \ref{A41-15}, \ref{norm41-16}\\
$A_{5,5}$ & One orbit of planes, $R_{16}$--$R_{18}$ & Theorems \ref{A55-15}, \ref{norm55-16}\\
$A_{5,6}$ & A unique admissible weight plane, $R_{19}$ & Theorem~\ref{A56-14}
\end{longtable}

\begin{proof}[Completion of the proof of Theorem~\ref{main07}]
Consider an action satisfying the hypotheses of the theorem. By Theorem~\ref{criterion01} the group has dimension six. Fix the first point and its isotropy subalgebra $\h$. Local transitivity implies that the orbits generated by small flows are open, so on a connected manifold there is only one orbit. In particular, a finite composition of inner automorphisms takes $\h$ to the isotropy subalgebra of the second point. This gives a pair satisfying \eqref{pairdet01}. Any ideal contained in $\h$ also lies in the conjugate subalgebra and must therefore vanish.

\emph{Exhaustion of the cases.} For a nonsolvable algebra we apply Lemma~\ref{rad6-13}. When the image of the isotropy subalgebra has dimension two, the kernel of its projection is a line in the radical. Choosing this line and lifts of the two basis elements of the Borel subalgebra accounts for all subspaces with the given image and kernel. Theorem~\ref{nonres-main13} solves the closure and complementarity conditions for precisely these data.

In the solvable case put $Q=\tL/\mathfrak n$. By Theorem~\ref{nilfilter13} we may choose a linear section $s:Q\to\h$. Since $Q$ is abelian, all remaining brackets are determined by
\[
 D_q=\operatorname{ad}s(q)|_{\mathfrak n},\qquad
 c(q,r)=[s(q),s(r)]\in L.
\]
We have $D_qL\subset L$ and $[D_q,D_r]=\operatorname{ad}c(q,r)|_{\mathfrak n}$. Thus we cannot assume in advance that commuting lifts exist. If $\dim\mathfrak n=3$ then $L=0$, and if $\dim\mathfrak n=5$ then $\dim Q=1$, so $c=0$ in both cases. If $\dim\mathfrak n=4$, take a basis $q_1,q_2$ and write $c(q_1,q_2)=c_0l$, $L=\R l$, and $D_{q_i}l=\alpha_i l$. Replacing $s(q_i)$ by $s(q_i)+t_i l$ changes $c_0$ to
\[
 c_0+\alpha_1t_2-\alpha_2t_1.
\]
A nonzero character therefore allows us to eliminate $c_0$. Among the remaining types, the character can vanish only for $\mathfrak h_3\oplus\R$. In this case the proof of Theorem~\ref{heis4-13} first normalizes the derivations themselves, taking account of their commutator. Once the coefficient of $Z$ in the image of $V$ is eliminated, the derivations commute, so $c_0=0$ since $[U,V]=Z\ne0$. This accounts for all brackets between lifts.

For $\dim\mathfrak n=5$, condition \eqref{pairdet01} reduces to finding an abelian plane $L$ and a single derivation preserving it. Indeed, any such derivation $\mathcal D$ defines the semidirect product $\mathfrak n\rtimes_{\mathcal D}\R$ and its subalgebra $L\rtimes_{\mathcal D}\R$ without further Jacobi conditions. It remains to check that the nilradical is precisely $\mathfrak n$ and that complementarity holds. By Lemma~\ref{nilabel14} the quotient $\mathfrak n/(L+J)$ is one-dimensional. Zero weight on this quotient precludes complementarity, since $L+J$ is then invariant under $\mathcal D$ and contains every difference $\exp(\operatorname{ad}v)H-H$ for $v\in\mathfrak n$. A nonzero weight ensures that no element outside $\mathfrak n$ acts nilpotently in the adjoint representation. Lemma~\ref{rank-reduction09} verifies the remaining rank condition for each admissible plane. Section~\ref{niltypes21} derives the list of nilradicals. For each of them the table records the outcome of the analysis of $L$ and the lifts. We obtain $2+5+12=19$ solvable families.

\emph{Uniqueness.} An isomorphism of pairs preserves solvability, the radical, and the nilradical. In the nonsolvable case it preserves the module structure of the radical and its bracket. In the case of scalar action, the position of the line relative to $[\mathfrak r,\mathfrak r]$ singles out $N_7$, while the relations \eqref{diag-h13} and the invariants following them distinguish the remaining classes. In the solvable case we use Section~\ref{unique-int11}. For $A_{4,1}$ the rank of the adjoint operator and the position of the line relative to $J$ are invariant. For $\mathfrak h_3\oplus\R$ the characters on the three distinguished subquotients are invariant, as is the projective class of the corresponding form when weights coincide. For a five-dimensional nilradical the normalization on $\mathfrak n/(L+J)$ rules out further rescaling. An isomorphism of normalized pairs acts on $\mathfrak n$ by an automorphism carrying $L$ to $L'$ and changes the chosen lift by an element of $L'$. There is no further freedom. Hence the invariants of Theorems~\ref{A51-13}, \ref{A52-14}, \ref{norm41-16}, \ref{norm55-16}, and \ref{A56-14} apply. They are preserved even by automorphisms outside the identity component.

\emph{Realization.} Conversely, the tables of finite transformations and the computations of their vector fields in Sections~\ref{nonres-finite07} and~\ref{finite-to-pairs06} give precisely the stated pairs. By Theorem~\ref{regular-thm08} each corresponding action has a nonempty set of regular pairs. Proposition~\ref{equiv-pair02} now transfers completeness and uniqueness to germs of actions. The proof assumes neither the existence of translations nor the possibility of interchanging two points.
\end{proof}

\subsection{Order of vanishing of the determinant}\label{order21}
\begin{proposition}\label{ord21}
Let $(\tL,\h)$ be a pair from Theorem~\ref{main07}. Then $\nu(\tL,\h)=5$ in families \seriesid{R9} and \seriesid{R11}, and $\nu(\tL,\h)=3$ in all other families.
\end{proposition}
\begin{proof}
Fix $p$ and put $q=gp$. Choose a basis of $\tL$ starting with a basis of $\h_p$. In the evaluation determinant at $(p,q)$, the upper block of the first three columns is zero and that of the last three columns is invertible. After applying the differential of $g^{-1}$ to the lower block, its first three columns give the values of $\operatorname{Ad}(g^{-1})u_i$ at $p$. Expansion along the upper rows shows that the determinant equals the coefficient of the top exterior form in
\[
 \omega\wedge(\Lambda^3\operatorname{Ad}(g^{-1}))\omega
\]
multiplied by an analytic factor nonzero at the identity. Since $g\mapsto gp$ is a submersion, substitution preserves the degree of the lowest nonzero homogeneous term. Inversion $g\mapsto g^{-1}$ also preserves this order. The calculations in the proof of Theorem~\ref{regular-thm08} at $p=0$ give $d_x^5$ in the two indicated families and a lowest term of degree three in every other family. For instance, in $R_4$ this term is a nonzero multiple of $d_x^2d_z$, and in $N_7$ it is a nonzero multiple of $d_xd_y^2$. Thus these are the minimum orders over all directions. By Lemma~\ref{cyclic21} they are also the least values of $j$ for which $\omega\wedge V_j\ne0$.
\end{proof}

}

\section{Translation subgroups}\label{translations03}
Suppose that the action contains the group of translations. Let the columns of $K(p)$ be the values at $p$ of the three remaining basis fields. Subtracting the first three rows from the last three gives
\[
 \det\begin{pmatrix} I_3&K(p)\\ I_3&K(q)\end{pmatrix}
 =\det(K(q)-K(p)).
\]
We determine when such a choice of coordinates is possible.

\begin{proposition}\label{translation-criterion03}
Let $(\tL,\h)$ be the effective pair of a locally transitive action. Then the action is locally equivalent to one containing all translations if and only if there is an abelian subalgebra $\mathfrak a$ such that
\[\tL=\h\dotplus\mathfrak a.\]
The action is locally equivalent to an affine action containing all translations if and only if this subalgebra can be chosen to be an ideal.
\end{proposition}
\begin{proof}
The basis fields of $\mathfrak a$ commute and are linearly independent at the base point. Their joint flows give local coordinates in which these fields are constant. Conversely, the translation fields form an abelian subalgebra complementary to the isotropy subalgebra. If $\mathfrak a$ is an ideal, the inclusion $[X,\partial_i]\in\mathfrak a$ for $X\in\tL$ implies that all first derivatives of the coefficients of $X$ are constant. Hence every field is affine. The converse is immediate for an affine algebra containing all translations.
\end{proof}

\begin{proposition}\label{translation-table03}
Among the nonsolvable actions, exactly \seriesid{N1}, \seriesid{N2}, and \seriesid{N6} admit a translation subgroup. Among the solvable actions, precisely $R_1$--$R_3$, $R_6$--$R_8$, and $R_{13}$--$R_{18}$ admit such a subgroup. The translation subgroup can be chosen normal exactly in the following cases.
\[
 R_1,R_2,R_3,\quad R_6\ (B_0=0),\quad R_7,\quad R_8\ (b_0=0),\quad R_{16},R_{18}.
\]
\end{proposition}

\begin{proof}
The formulas in Section~\ref{forms:nonres} exhibit translations in all coordinates for the three nonsolvable families just listed.

For \seriesid{N3}--\seriesid{N5} and \seriesid{N7} the full algebra is $\mathfrak{gl}(2,\R)\ltimes\R^2$ with the standard action. An abelian subalgebra projects onto a commutative subalgebra of $\mathfrak{gl}(2,\R)$ of dimension at most two. A two-dimensional commutative subalgebra contains the identity matrix, since it is the centralizer of a nonscalar matrix. Thus if the image is two-dimensional, the intersection with $\R^2$ vanishes. If the image is one-dimensional, the intersection cannot have dimension two because the standard representation is faithful. If the image vanishes, the dimension is at most two. Hence no three-dimensional abelian subalgebra exists.

In the solvable case let $\mathfrak a$ denote a three-dimensional abelian subalgebra. In all the listed solvable families except $R_{13}$--$R_{15}$, the formulas in Section~\ref{forms:solv} exhibit the usual translations. In $R_{13}$--$R_{15}$ the fields
\[
 \partial_x+\tfrac12 y\partial_z,\qquad \partial_y+\tfrac12 x\partial_z,\qquad \partial_z
\]
become constant in the coordinates $(x,y,z-xy/2)$.

In $R_4,R_5$ the weights on $\mathfrak n$ are $a,b,a+b,2a+b$. Adding an element of the nilradical changes only the strictly triangular part of the matrix. If the image of $\mathfrak a$ in $\tL/\mathfrak n$ has dimension two, we can choose an element with all four weights nonzero. It cannot centralize the nonzero intersection $\mathfrak a\cap\mathfrak n$. If the image is one-dimensional, at most one weight vanishes on a generator of the image, whereas the intersection has dimension two. Thus $\mathfrak a\subset\mathfrak n$. An element with nonzero $e_1$-component centralizes in $\langle e_2,e_3,e_4\rangle$ only the line $\R e_4$. Consequently $\mathfrak a=\langle e_2,e_3,e_4\rangle$ contains $L$.

In $R_9$--$R_{12}$ put $W=\langle e_1,e_2,e_3,e_4\rangle$ in the notation of Theorem~\ref{A52-14}. In the two-dimensional nonabelian algebra $\tL/W$, the image of $\mathfrak a$ has dimension at most one. Every element outside $W$ acts on $W$ either with four distinct eigenvalues or by a single nilpotent Jordan block. The kernel has dimension at most one, whereas $\dim(\mathfrak a\cap W)\ge2$. Thus $\mathfrak a\subset W$ and $\mathfrak a\cap L\ne0$.

In $R_{19}$ the weights on the nilradical are proportional to $1,2,3,4,5$, whence $\mathfrak a\subset\mathfrak n$. Complementarity requires an element with nonzero $e_5$-component, since $L\subset\langle e_1,e_2,e_3,e_4\rangle$. In this four-dimensional subspace such an element centralizes only $\R e_1$, which is impossible by dimension.

We now determine when the complement can be an ideal. An abelian ideal lies in the radical. In $N_1$ the radical acts with rank two, while in $N_2,N_6$ it is nonabelian. In the solvable case an abelian ideal lies in the nilradical. In all cases listed as admitting a normal translation subgroup, normality of the usual translations follows from the affine form of the transformations.

In $R_6$ a three-dimensional abelian subalgebra of the nilradical contains the center, since its image modulo the center has dimension at most one. If $B_0\ne0$, one of the operators on the quotient is a nontrivial Jordan block. The unique invariant line is spanned by the image of $U$, precluding complementarity. In $R_8$ a complementary ideal contains an element with nonzero $T$-component and hence, by taking brackets with $U_i$, contains the entire center. It has the form $Z(\mathfrak n)+\R(T+u)$ with $u\in L$. The invariance condition $b+(A-I)u=0$ is equivalent to $b_0=0$.

In the basis of Theorem~\ref{norm41-16} for $R_{13}$--$R_{15}$, a complementary ideal contains $Y=x+\alpha u+\beta v+\gamma z+\eta w$. Then $[Y,u]=z$ lies in the ideal, but $[Y,z]=w\ne0$. In $R_{17}$, using the basis of Theorem~\ref{norm55-16} and the same expression for $Y$, we have $[u,Y]=w$ and $[Y,v]=z+\gamma w$. Modulo $\langle z,w\rangle$ the ideal is spanned by the image of $Y$, whereas $\mathcal D Y-Y\equiv u-\beta v/2$ does not lie on this line.
\end{proof}

\section{Extensions of the translation group with matrices of type 5}\label{omissions}\label{typeFive}

\begingroup
Let $\mathfrak a=\langle X_1,X_2,X_3\rangle$ be the translation algebra, with $X_i=\partial_{u_i}$. Extend its basis by the fields $Y_1,Y_2,Y_3$. Define matrices $T_i$ by
\[
 [X_i,Y_j]\equiv\sum_{k=1}^3(T_i)_{jk}Y_k\pmod{\mathfrak a}.
\]
Thus the operator induced on $\tL/\mathfrak a$ by $\operatorname{ad}X_i$ has matrix $T_i^{\mathsf T}$. Write $E_{ij}$ for the matrix units.

\begin{proposition}\label{twoextensions}
Suppose the action satisfies the hypotheses of Theorem~\ref{main07}. Then a basis satisfying
\begin{equation}\label{twoimages}
 T_1=E_{12},\qquad T_2=E_{13},\qquad T_3=E_{12}+E_{13}
\end{equation}
exists in some local coordinates precisely for the actions \seriesid{N1} and \seriesid{N2}.
\end{proposition}
\begin{proof}
In the formulas for \seriesid{N1} and \seriesid{N2} take $\eta=0,1$, respectively. In addition to the translation fields take
\[
\begin{aligned}
 Y_1&=x^2\partial_x+xy\partial_y+(x+\eta y^2/2)\partial_z,\\
 Y_2&=2x\partial_x+y\partial_y+\partial_z,\qquad
 Y_3=x\partial_y+\eta y\partial_z .
\end{aligned}
\]
We have $[\partial_x,Y_1]=Y_2$, $[\partial_y,Y_1]=Y_3$, and $[\partial_z,Y_1]=0$. All first derivatives of the coefficients of $Y_2,Y_3$ are constant. The change of variables
\[
 x=u_1+u_3,\qquad y=u_2+u_3,\qquad z=u_3
\]
has unit Jacobian and yields \eqref{twoimages}. For the column order $X_1,X_2,X_3,Y_1,Y_2,Y_3$, the evaluation determinant is $2(x_2-x_1)^3$. It is nonzero on the product of sufficiently small neighborhoods of any two points with distinct first coordinates.

Conversely, suppose \eqref{twoimages} holds. On $\tL/\mathfrak a$ the sum of the images of the operators $\operatorname{ad}X$, $X\in\mathfrak a$, equals the intersection of their kernels and has dimension two. The operators themselves span a two-dimensional space. For each $X\in\mathfrak a$ the operator $\operatorname{ad}X$ is nilpotent on $\tL$, since it is nilpotent on the quotient and zero on $\mathfrak a$.

If $\tL$ is solvable then $\mathfrak a\subset\mathfrak n$ by Lie's theorem, since all diagonal characters of the adjoint representation vanish on $\mathfrak a$. The inclusion $[\tL,\tL]\subset\mathfrak n$ implies $\dim\mathfrak n\ge5$. Theorem~\ref{nilfilter13} gives $\dim\mathfrak n=5$. Thus $\mathfrak n/\mathfrak a$ as a vector space coincides with the above intersection of kernels. Consequently $\mathfrak a$ is an ideal of $\mathfrak n$. The two-dimensional nilpotent quotient algebra is abelian, so $[\mathfrak n,\mathfrak n]\subset\mathfrak a$. For $H\notin\mathfrak n$ the map
\[
 \mathfrak a\longrightarrow\mathfrak n/\mathfrak a,\qquad
 X\longmapsto [X,H]+\mathfrak a
\]
has rank two and vanishes on $[\mathfrak n,\mathfrak n]$. This is impossible because the derived algebra of each of the five admissible five-dimensional nilradicals has dimension at least two.

In the nonsolvable case Proposition~\ref{translation-table03} leaves \seriesid{N1}, \seriesid{N2}, and \seriesid{N6}. In the last case $\tL=\mathfrak{sl}_2(\R)\oplus\mathfrak{aff}(\R)\oplus\R$. The projection of $\mathfrak a$ onto the first summand has dimension at most one, and its projection onto the second lies in the derived line by nilpotency of the adjoint operators. By dimension $\mathfrak a$ contains both this line and the central summand. Both act trivially on $\tL/\mathfrak a$, contradicting the linear independence of $T_1,T_2$.
\end{proof}

\begin{remark}
Theorem~2 of \cite[p.~71]{kyrov} asserts uniqueness of the algebra for matrices of type~5 up to changes of coordinates and isomorphism. For this fixed matrix type the list omits \seriesid{N1} and \seriesid{N2}. Indeed, in the notation of \cite[p.~64]{kyrov}, equation~\eqref{twoimages} has $\lambda=\mu=\nu=0$ and $\mu_2=\nu_1=\nu_2=1$. All three matrices are nonzero. Any triple of type~5 with zero diagonals and $\mu_2\ne0$ reduces to \eqref{twoimages} by a linear change of coordinates, since the map $X\mapsto T_X$ has image $\langle E_{12},E_{13}\rangle$.

The algebra given in Theorem~2 of \cite[p.~68, formula~(2.3)]{kyrov} is solvable. Indeed, the three exponential fields in (2.3) commute and span an ideal with abelian quotient. In both examples constructed above, however, $Y_2,Y_1,-\partial_x$ form a standard triple in $\mathfrak{sl}_2(\R)$. The examples themselves are distinguished by the bracket $[\partial_y,Y_3]=\eta\partial_z$ in the radical. This observation concerns the uniqueness assertion for matrices of type~5. A single action may admit different translation subgroups.

We identify the step at which these examples are lost. In the notation of formula (2.5) in \cite[pp.~68--69]{kyrov}, the quadratic part of the first field is $Q=xA+yB$, where
\[
 A=x\partial_x+\tfrac12 y\partial_y,\qquad B=\tfrac12(x\partial_y+\eta y\partial_z).
\]
Here $A,B$ are the linear fields denoted there by $Y_2,Y_3$. We have $\partial_x Q=2A$ and $\partial_y Q=2B$, where the derivatives are taken coefficientwise. Hence the relation $\partial_y Q=\gamma A+(\delta+1)B$ gives $\gamma=0$ and $\delta=1$. Interchanging the variables and the corresponding fields preserves these relations. Thus the assumption $\gamma\ne0$ does not follow from $\gamma^2+\delta^2\ne0$.

The action $N_1$ also occurs in \cite[formula~(3.9)]{kyrov} for matrices of type~6. Denote the coordinates in that formula by $(s,t,w)$. The change of coordinates $(x,y,z)=(t,s-t^2/3,w)$ takes the three fields $Y_1,Y_2,Y_3$ in (3.9) to our $Y_1,Y_3,Y_2-\partial_z$, respectively, for $\eta=0$, and takes $\partial_t$ to $\partial_x-2Y_3/3$. Thus the same algebra of vector fields occurs with different translation subalgebras.

In $N_2$, by contrast, all abelian complements are conjugate under automorphisms of the pair. In the notation of \eqref{borellift13}, the projection of a complement $\mathfrak a$ onto $\mathfrak{sl}_2$ is one-dimensional, since the radical is nonabelian and the centralizer of any nonzero element of $\mathfrak{sl}_2$ is one-dimensional. The plane of intersection with the radical contains $Z$ and projects modulo the center onto a line distinct from $\R U$. Conjugation by $\exp(tE)$ preserves $\h$ and takes this line to $\R V$ for a suitable $t$. A generator of the projected algebra must now annihilate $V$ in the standard module, so it is proportional to $F$. Subtracting multiples of $V,Z$ gives a lift $F+cU$. Since $[F+cU,V]=cZ=0$, we have $c=0$. Thus $\mathfrak a=\langle F,V,Z\rangle$ up to this conjugation. Changing the translation subgroup in $N_2$ therefore leaves the representation type on $\tL/\mathfrak a$ unchanged.
\end{remark}
\endgroup

\section{Conclusion}\label{sec:concl}
The 26 families exhaust the locally sharply doubly transitive actions in dimension three. For every family we have given the finite transformations and all regular pairs. Fifteen families admit a translation subgroup. In eight of them it can be chosen normal under the conditions in Proposition~\ref{translation-table03}. In families \seriesid{R9} and \seriesid{R11} the evaluation determinant vanishes to order five along the diagonal, and in all other families to order three.

\clearpage\phantomsection\label{nav:biblio}

\section*{Use of tools}
\addcontentsline{toc}{section}{Use of tools}
\tooluse{Artificial intelligence tools were used to assist with typesetting the manuscript, checking calculations, and translating it into English.}

\end{document}